\documentclass[a4paper]{article}
\usepackage{hyperref}

\hypersetup{
  colorlinks=true,
  linkcolor=black,
  citecolor=black
}
\usepackage{macro}

\title{
  Construction of solutions to the Yang-Baxter equation and the reflection equation in tensor categories
}
\author{
  Takumi Shuto
  \thanks{
    Department of Mathematics,
    Graduate School of Science,
    Hokkaido University,
    Sapporo 0600810,
    Japan;
    E-mail: math.takumi.shuto@math.sci.hokudai.ac.jp
  }
}
\date{\today}

\begin{document}

\maketitle

\begin{abstract}
  We present new constructions of solutions to the Yang-Baxter equation and the reflection equation in tensor categories. Following these constructions, we introduce several examples of these solutions in the tensor categories $\Set$ of sets and $\Ql$ of quivers over a group $\Lambda$.
\end{abstract}

\tableofcontents

\section{Introduction}

The Yang-Baxter equation (YBE) appeared in the work of a quantum mechanical many body problem by McGuire~\cite{McGuire} and Yang~\cite{Yang}, and the reflection equation (RE) in the work of quantum scattering on a half-line in \cite{Cherednik1984}.
They were first studied in a vector space $V$ with a tensor product $\otimes$.
Solutions to the YBE and the RE have been obtained in several tensor categories such as the category of vector spaces and linear maps $\mathbf{Vect}_\mathbb{C}$, the category of sets and maps $\Set$, the category $\Set_\Lambda$ that morphisms are maps with parameters, and the category of quivers $\Ql$.

Nowadays, we can define the YBE and the RE in general tensor categories.
To understand the nature of the YBE and the RE, it is important to discover new solutions in each tensor categories and establish constructions that unify new and known solutions in general tensor categories.

\cite{Shibukawa2005} introduced solutions to the YBE in $\Set_\Lambda$ over a nonempty set $\Lambda$ called dynamical Yang-Baxter maps (dYBM).
\cite{Shibukawa2007} constructed dYBM in $\Set_\Lambda$ by left quasigroups $\Lambda$ and ternary operations and showed necessary and sufficient conditions in terms of the ternary operations for the specific maps satisfying the YBE.
\cite{MatsumotoShibukawa2015} claims to construct solutions by morphisms: multiplications and comultiplications in general tensor categories.
\cite{Matumoto_Shimizu2018} initiated a quiver-theoretical approach for the study of the YBE in $\Set_\Lambda$, which can embed $\Set_\Lambda$ into $\Ql$ with vertices $\Lambda$.

\cite{Commer2019} introduced solutions to the RE by a skew brace $(A,\circ,\cdot)$ and an action $(X,\circ,\pi)$ of it in $\Set$.
\cite{Ashikaga_Shibukawa} extended these solutions as morphisms in $\Set_\Lambda$ to be depend on parameters in a group $\Lambda$.
Moreover, these solutions were translated into morphisms in general tensor categories as a construction of solution to the RE.

Our first main result is three sufficient conditions for morphisms $\sigma\colon A\otimes A\to A\otimes A$ satisfying the YBE (Theorem $\ref{Y:suff:thm:YBM}$).
All three sufficient conditions require $m\sigma=m$ and monicity of $(m\otimes1_A,1_A\otimes m)$.
Each of these three sufficient conditions also requires \emph{"left weak braided"}, \emph{"right weak braided"}, and \emph{"weak braided"} defined in this paper.
We will also introduce several examples of solutions satisfying these sufficient conditions in tensor categories $\Set$ and $\Ql$.

The YBE was often yielded by mainly braidedness of semigroup or monoid in some previous researchs.
In this paper, we define \emph{"left weak braided"}, \emph{"right weak braided"}, and \emph{"weak braided"} as weaker forms of the braidedness and show the YBE from these weak braidedness.
One of the importances of this result is that the YBE can be yield even in cases that one of the two condition \emph{"left weak braided"} and \emph{"right weak braided"} is not enjoyed.
Using these construcitons, we can partially unify known solutions of $\Set$ called Wada-type representations~\cite{Wada1992} in general tensor categories (Proposition $\ref{Y:set:prp:YBM}$).

Our second main result is a construction of solutions to the RE by means of two theorems.
Firstly, morphisms $\tau$ and $\rho$ satisfying three mixed braid relations construct solution $\kappa\coloneq \tau\rho$ to the RE on $A\otimes A$ (Theorem $\ref{R:const:thm:taurho}$).
Then, we change solutions $\kappa$ on $A\otimes A$ to solutions on $A\otimes X$ by left-unitality of $(A,m,\eta)$ and specific morphisms $m_X$ and $\iota$ (Theorem $\ref{R:const:thm:others}$).
Corollary $\ref{R:const:cor:all}$ is a unification of these two main theoresms.
We will also introduce several examples of solutions following this construction in a tensor category $\Ql$.

Our construction of solutions to the RE is new comparing to previous researchs.
\cite{Ashikaga_Shibukawa} construct solutions to the RE for solutions to the YBE such that $(A,m,\eta,\sigma)$ is a braided monoid in general tensor categories.
In contrast, one of characteristics of our construction is that we don't require braided monoid but left-unitality.
Moreover, the classes of solutions obtained by our and previous constructions partially overlap.

We got the main results as follows:
Firstly, referring solutions to the YBE and the RE in previous research, we prepared candidates for solutions in tensor categories such as $\Set$ and $\Ql$.
Secondly, we computed these candidates by writing computer programs to check whether they satisfy the YBE and the RE.
Then, we unified new and known solutions in general tensor categories.

The organization of this paper is as follows:
In Section $\ref{cat}$, we first define tensor categories, the YBE, and the RE.
We also define Yang-Baxter morphisms (YBM) and reflection morphisms (RM) as solutions to the YBE and the RE, respectively.
Moreover, we introduce some basic propositions and definitions such as category-theoretical monoids for Section $\ref{Y}$ and Section $\ref{R}$.
In Section $\ref{Y}$, we construct YBM in general tensor categories (Theorem $\ref{Y:suff:thm:YBM}$).
We will also introduce several examples of YBM following the construction in tensor categories $\Set$ in Section $\ref{Y:set}$ and $\Ql$ in Section $\ref{Y:quiv}$.
In Section $\ref{R}$, we construct RM in general tensor categories (Theorem $\ref{R:const:thm:taurho},\ref{R:const:thm:others},$ and Corollary $\ref{R:const:cor:all}$).
Firstly, for the Section $\ref{R:quiv}$, we will show some propositions in $\Set$ in Section $\ref{R:set}$.
Then, using these propositions in $\Set$, we introduce several examples of RM following the constructions in a tensor category $\Ql$ in Section $\ref{R:quiv}$.

\section{Tensor category}
\label{cat}

In Section $\ref{cat}$, we introduce tensor categories, the Yang-Baxter equation, the reflection equation, and category-theoretical monoid.
Moreover,
 we define Yang-Baxter morphisms and reflection morphisms as solutions to the Yang-Baxter equation and the reflection equation, respectively.

\subsection{Tensor categories}

\begin{dfn}[Tensor category]
  \label{cat:dfn:tensor}
  Let $\C$ be a category equipped with:
  \begin{itemize}
    \item a functor $\otimes\colon \C\times\C\to\C$ called a tensor product;
    \item a natural isomorphism $\alpha\colon \otimes(\otimes\times\id_\C)\to\otimes(\id_\C\times\otimes)$ called an associator;
    \item an object $I_\C\in\C$ called a unit;
    \item a natural isomorphism $l\colon \otimes(I_\C\times\id_\C)\to\id_\C$ called a left unitor;
    \item a natural isomorphism $r\colon \otimes(\id_\C\times I_\C)\to\id_\C$ called a right unitor.
  \end{itemize}
  If they satisfy the pentagon axiom
  \begin{align*}
    (1_W\otimes \alpha_{XYZ})\alpha_{WX\otimes YZ}(\alpha_{WXY}\otimes1_Z)
    =\alpha_{WXY\otimes Z}\alpha_{W\otimes XYZ}
  \end{align*}
  and the triangle axiom
  \begin{align*}
    (1_X\otimes l_Y)\alpha_{XIY}=r_X\otimes1_Y
  \end{align*}
  for every $W,X,Y,Z\in\C$,
  then we call $\C\coloneq(\C,\otimes,I,\alpha,l,r)$ a tensor category.
\end{dfn}

For a nonempty set $\Lambda$, we define a tensor category $\Ql$ .

\begin{ex}[$\Ql$]
  An object of $\Ql$ is a triplet $(X,\fs_X,\ft_X)$ of a set $X$ and maps $\fs_X,\ft_X\colon X\to \Lambda$. For objects $(X,\fs_X,\ft_X)$ and $(Y,\fs_Y,\ft_Y)$, a morphism of $\Ql$ $f\colon (X,\fs_X,\ft_X)\to (Y,\fs_Y,\ft_Y)$ is a map $f\colon X\to Y$ satisfying
  \begin{align*}
    \fs_X(x)=\fs_Y(f(x)),\quad
    \ft_X(x)=\ft_Y(f(x))\quad
    (\forall x\in X).
  \end{align*}
  For morphisms $f\colon (X,\fs_X,\ft_X)\to(Y,\fs_Y,\ft_Y)$ and $g\colon (Y,\fs_Y,\ft_Y)\to(Z,\fs_Z,\ft_Z)$, we define a composition of morphisms $g\circ f\colon(X,\fs_X,\ft_X)\to(Z,\fs_Z,\ft_Z)$ by the composition of maps $g\circ f\colon X\to Z$ and the identity morphism $1_{(X,\fs_X,\ft_X)}\colon (X,\fs_X,\ft_X)\to(X,\fs_X,\ft_X)$ by the identity map $\id_X\colon X\to X$.
  This $\Ql$ is a category.
  For simplicity, we write $(X,\fs_X,\ft_X)$ as $X$.

  For objects $X,X'\in\Ql$ we define a tensor product $X\otimes X'$ by a triplet $(X\boxtimes X',\fs_{X\boxtimes X'},\ft_{X\boxtimes X'})$ of a set $X\boxtimes X'\coloneq\{(x,x')\in X\times X'|\mathfrak{t}_X(x)=\mathfrak{s}_{X'}(x')\}$ and maps $\mathfrak{s}_{X\otimes X'},\mathfrak{t}_{X\otimes X'}\colon X\otimes X'\to \Lambda$:
  \begin{align*}
    \mathfrak{s}_{X\otimes X'}(x,x')=\mathfrak{s}_X(x),\quad
    \mathfrak{t}_{X\otimes X'}(x,x')=\mathfrak{t}_{X'}(x')\quad
    ((x,x')\in X\boxtimes X').
  \end{align*}
  For morphisms $f\colon X\to Y$ and $f'\colon X'\to Y'$, we define a tensor product $f\otimes f'\colon X\otimes X'\to Y\otimes Y'$ by a map $f\otimes f'\coloneq f\times f'|_{X\boxtimes X'}\colon X\boxtimes X'\to Y\boxtimes Y'$.

  Moreover, we define the unit object $I\coloneq I_{\Ql}\in\Ql$, the associator $\alpha$, the left unitor $l$, and the right unitor $r$ as follows $(X,Y,Z\in\Ql,x\in X,y\in Y,z\in Z,\lambda\in I)$:
  \begin{align*}
    (I,\fs_I,\ft_I)\coloneq(\Lambda,\id_\Lambda,\id_\Lambda),\quad
    \alpha_{XYZ}((x,y),z)=(x,(y,z)),\quad
    l_X(\lambda,x)=x,\quad
    r_X(x,\lambda)=x.
  \end{align*}
  This $\Ql\coloneq(\Ql,\otimes,I_{\Ql},\alpha,l,r)$ is a tensor category.
\end{ex}

\subsection{The Yang-Baxter equation and the reflection equation}
Let $\C\coloneq(\C,\otimes,I_{\C},\alpha,l,r)$ be a tensor category.
For objects $A,X\in\C$, we take morphisms $\sigma$ and $k$ as
\begin{itemize}
  \item $\sigma\colon A\otimes A\to A\otimes A$,
  \item $k\colon A\otimes X\to A\otimes X$.
\end{itemize}

\begin{dfn}[The Yang-Baxter equation and Yang-Baxter morphism]
  \label{cat:dfn:YBM}
  For a morphism $\sigma$, we define the Yang-Baxter equation by
  \begin{align}
    \label{cat:dfn:YBE:eq}
    \begin{split}
      &
      \alpha_{AAA}(\sigma\otimes1_A)
      \alpha_{AAA}\inv(1_A\otimes\sigma)
      \alpha_{AAA}(\sigma\otimes1_A)\\
      =&
      (1_A\otimes\sigma)\alpha_{AAA}
      (\sigma\otimes1_A)\alpha_{AAA}\inv
      (1_A\otimes\sigma)\alpha_{AAA}.
    \end{split}
  \end{align}
  We call $\sigma$ a Yang-Baxter morphism on $A\otimes A$ iff $\sigma$ satisfies the Yang-Baxter equation.
\end{dfn}

\begin{dfn}[The reflection equation and reflection morphism]
  \label{cat:dfn:RM}
  For a Yang-Baxter morphism $\sigma$ and a morphism $k$, we define the reflection equation by
  \begin{align*}
    \big\{
      \alpha_{AAX}(\sigma\otimes1_X)\alpha_{AAX}\inv(1_A\otimes k)
    \big\}^2
    =
    \big\{
      (1_A\otimes k)\alpha_{AAX}(\sigma\otimes1_X)\alpha_{AAX}\inv
    \big\}^2.
  \end{align*}
  We call $k$ a reflection morphism on $A\otimes X$ for $\sigma$ iff $k$ satisfies the reflection equation.
\end{dfn}

Reflection morphisms can be regarded as a generalization of the square of Yang-Baxter morphisms.

\begin{prp}
  \label{cat:prp:sigma^2}
  The square $\sigma^2$ of a Yang-Baxter morphism $\sigma$ is a reflection morphism on $A\otimes A$ for $\sigma$.
\end{prp}

\begin{proof}
  We will show 
  \begin{align*}
    \big\{
      \alpha_{AAA}(\sigma\otimes1_A)\alpha_{AAA}\inv(1_A\otimes \sigma^2)
    \big\}^2
    =
    \big\{
      (1_A\otimes \sigma^2)\alpha_{AAA}(\sigma\otimes1_A)\alpha_{AAA}\inv
    \big\}^2.
  \end{align*}
  Applying the Yang-Baxter equation $(\ref{cat:dfn:YBE:eq})$ repeatedly,
  \begin{align*}
    &
    \textrm{LHS}\\
    =&
    \alpha_{AAA}(\sigma\otimes1_A)\alpha_{AAA}\inv(1_A\otimes\sigma)
    (1_A\otimes\sigma)
    \alpha_{AAA}(\sigma\otimes1_A)\alpha_{AAA}\inv(1_A\otimes\sigma)\alpha_{AAA}\alpha_{AAA}\inv
    (1_A\otimes\sigma)\\
    =&
    \alpha_{AAA}(\sigma\otimes1_A)\alpha_{AAA}\inv(1_A\otimes\sigma)
    \alpha_{AAA}(\sigma\otimes1_A)\alpha_{AAA}\inv(1_A\otimes\sigma)
    \alpha_{AAA}(\sigma\otimes1_A)\alpha_{AAA}\inv(1_A\otimes\sigma)\\
    =&
    (1_A\otimes\sigma)\alpha_{AAA}(\sigma\otimes1_A)\alpha_{AAA}\inv(1_A\otimes\sigma)
    \alpha_{AAA}\alpha_{AAA}\inv
    (1_A\otimes\sigma)\alpha_{AAA}(\sigma\otimes1_A)\alpha_{AAA}\inv(1_A\otimes\sigma).
  \end{align*}

  Similarly, the following holds for the RHS.
  \begin{align*}
    &
    \textrm{RHS}\\
    =&
    (1_A\otimes\sigma)
    (1_A\otimes\sigma)\alpha_{AAA}(\sigma\otimes1_A)\alpha_{AAA}\inv
    (1_A\otimes\sigma)\alpha_{AAA}\alpha_{AAA}\inv
    (1_A\otimes\sigma)\alpha_{AAA}(\sigma\otimes1_A)\alpha_{AAA}\inv\\
    =&
    (1_A\otimes\sigma)\alpha_{AAA}(\sigma\otimes1_A)\alpha_{AAA}\inv
    (1_A\otimes\sigma)\alpha_{AAA}(\sigma\otimes1_A)\alpha_{AAA}\inv
    (1_A\otimes\sigma)\alpha_{AAA}(\sigma\otimes1_A)\alpha_{AAA}\inv\\
    =&
    (1_A\otimes\sigma)\alpha_{AAA}(\sigma\otimes1_A)\alpha_{AAA}\inv
    (1_A\otimes\sigma)
    (1_A\otimes\sigma)\alpha_{AAA}(\sigma\otimes1_A)\alpha_{AAA}\inv
    (1_A\otimes\sigma)\alpha_{AAA}\alpha_{AAA}\inv.
  \end{align*}
  Therefore, the claim holds.
\end{proof}

\subsection{Monoids in tensor categories}
\label{cat:monoid}
We will introduce definitions and propositions for the main theorems.

Let $\C\coloneq(\C,\otimes,I_{\C},\alpha,l,r)$ be a tensor category.
For an object $A\in\C$, we take morphisms $m$ and $\eta$ as
\begin{itemize}
  \item $m\colon A\otimes A\to A$,
  \item $\eta\colon I_\C\to A$.
\end{itemize}
For an object $X\in\C$ and a morphism $\eta$, we define morphisms $\delta^l_X$ and $\delta^r_X$ by
\begin{itemize}
  \item $\delta^l_X \coloneq (\eta\otimes1_X)l_X\inv \colon X\to A\otimes X$,
  \item $\delta^r_X \coloneq (1_X\otimes\eta)r_X\inv \colon X\to X\otimes A$.
\end{itemize}
Using the naturality of $l$ and $r$ and these morphisms, we define natural transformations $\delta^l$ and $\delta^r$ by
\begin{itemize}
  \item \(
    \delta^l
    \coloneq
    \{\delta^l_X\colon X\to A\otimes X|X\in\C\}\colon \id_\C\to A\otimes\id_\C
  \),
  \item \(
    \delta^r
    \coloneq
    \{\delta^r_X\colon X\to X\otimes A|X\in\C\}\colon \id_\C\to \id_\C\otimes A
  \).
\end{itemize}

Proposition \(
  \ref{cat:prp:dlr}
\) will be used in proofs of the main theorems.
We can show Proposition \(
  \ref{cat:prp:dlr}
\) by Proposition \(
  \ref{cat:prp:lr}
\)~\cite[Lemma XI.2.2]{Quantum_Grps}.

\begin{prp}
  \label{cat:prp:lr}
  For objects $X,Y\in\C$, $l_{X\otimes Y}\alpha_{I_\C,X,Y}=l_X\otimes1_Y$ and $r_{X\otimes Y}=(1_X\otimes r_Y)\alpha_{X,Y,I}$.
\end{prp}

\begin{prp}
  \label{cat:prp:dlr}
  For object $A,X,Y\in\C$, \(
    \delta^l_{X\otimes Y}=\alpha_{AXY}(\delta^l_X\otimes1_Y)
  \) and \(
    \delta^r_{X\otimes Y}=\alpha_{XYA}\inv(1_X\otimes\delta^r_Y)
  \).
\end{prp}

We will define associativity, unitality, and monoid for an object $A$ with morphisms $m$ and $\eta$.

\begin{dfn}[Associativity]
  We call $(A,m)$ associative iff $m(m\otimes 1_A)=m(1_A\otimes m)\alpha_{AAA}$.
\end{dfn}

\begin{dfn}[Unitality]
  We call $(A,m,\eta)$
  \begin{itemize}
    \item left-unital iff $m(\eta\otimes1_A)=l_A$
    (or $m\delta^l_A=1_A$);
    \item right-unital iff $m(1_A\otimes\eta)=r_A$
    (or $m\delta^r_A=1_A$);
    \item unital iff left-unital and right-unital.
  \end{itemize}
\end{dfn}

\begin{dfn}[Monoid]
  We call $(A,m,\eta)$ a monoid iff associative and unital.
\end{dfn}

\section{The Yang-Baxter equation}
\label{Y}
In this section, we will construct Yang-Baxter morphisms by means of Theorem \(
  \ref{Y:suff:thm:YBM}
\), and introduce some examples of Yang-Baxter morphisms in tensor categories $\Set$ and $\Ql$.

Let $\C=(\C,\otimes,I,\alpha,l,r)$ be a tensor category and $A\in\C$.
For simplicity, we consider the associator $\alpha$ as a identity natural transformation.

For morphisms
\begin{itemize}
  \item $\sigma\colon A\otimes A \to A\otimes A$,
  \item $m\colon A\otimes A\to A$,
  \item $\eta\colon I\to A$,
  \item $S\colon A^{\otimes3}\to A^{\otimes3}$,
\end{itemize}
we define morphisms $\delta^l,\delta^r,\Delta^l,\Delta^r,M^l$ and $M^r$ by Section \(
  \ref{cat}
\) and 
\begin{itemize}
  \item \(
    \Delta^l\coloneq S(\delta^l_A\otimes1_A)
    \colon A^{\otimes2}\to A^{\otimes3},
  \)
  \item \(
    \Delta^r\coloneq S(1_A\otimes\delta^r_A)
    \colon A^{\otimes2}\to A^{\otimes3},
  \)
  \item \(
    M^l\coloneq (1_A\otimes m)(\sigma\otimes1_A)
   \colon A^{\otimes3}\to A^{\otimes2},
  \)
  \item \(
    M^r\coloneq (m\otimes1_A)(1_A\otimes\sigma)
    \colon A^{\otimes3}\to A^{\otimes2}.
  \)
\end{itemize}

\subsection{Construction}
\label{Y:suff}
The following definitions and propositions are for Theorem \(
  \ref{Y:suff:thm:YBM}
\).

\begin{prp}
  \label{Y:suff:prp:basic}
  The following holds:
  \begin{itemize}
    \item \(
      (\ref{Y:suff:prp:basic:eq1:m1S_1m})
      \Rightarrow
      (\ref{Y:suff:prp:basic:eq2:m11D1_SDm1});
    \)
    \item \(
      (\ref{Y:suff:prp:basic:eq3:1mS_m1})
      \Rightarrow
      (\ref{Y:suff:prp:basic:eq4:11m1D_SD1m}).
    \)
  \end{itemize}
  Here, \(
    (\ref{Y:suff:prp:basic:eq1:m1S_1m}),
    (\ref{Y:suff:prp:basic:eq2:m11D1_SDm1}),
    (\ref{Y:suff:prp:basic:eq3:1mS_m1}),
  \) and \(
    (\ref{Y:suff:prp:basic:eq4:11m1D_SD1m})
  \) are given by
  \begin{align}
    & \label{Y:suff:prp:basic:eq1:m1S_1m}
    (m\otimes1_A)S=1_A\otimes m,\\
    & \label{Y:suff:prp:basic:eq2:m11D1_SDm1}
    (m\otimes1_A)\Delta^l=\delta^l_Am,\\
    & \label{Y:suff:prp:basic:eq3:1mS_m1}
    (1_A\otimes m)S=m\otimes1_A,\\
    & \label{Y:suff:prp:basic:eq4:11m1D_SD1m}
    (1_A\otimes m)\Delta^r=\delta^r_Am.
  \end{align}
\end{prp}

\begin{proof}
  We can show \(
    (\ref{Y:suff:prp:basic:eq2:m11D1_SDm1})
  \) by the definition of $\Delta^l$, \(
    (\ref{Y:suff:prp:basic:eq1:m1S_1m})
  \), Proposition \(
    \ref{cat:prp:dlr}
  \), and the naturality of $\delta^l$.
  Similarly, we can also show \(
    (\ref{Y:suff:prp:basic:eq4:11m1D_SD1m})
  \) by the definition of $\Delta^r$, \(
    (\ref{Y:suff:prp:basic:eq3:1mS_m1})
  \), Proposition \(
    \ref{cat:prp:dlr}
  \), and the naturality of $\delta^r$.
\end{proof}

\begin{dfn}[Monic]
  We call a pair of morphisms $(f\colon Y\to Z,g\colon Y\to Z)$ monic iff $f\phi=f\psi$ and $g\phi=g\psi$ imply $\phi=\psi$ for every object $X$ and morphisms $\phi,\psi\colon X\to Y$.
\end{dfn}

\begin{prp}
  \label{Y:suff:prp:monic}
  If $(m\otimes1_A,1_A\otimes m)$ is monic, then the following holds:
  \begin{itemize}
    \item \(
      (\ref{Y:suff:prp:basic:eq1:m1S_1m}),
      (\ref{Y:suff:prp:basic:eq3:1mS_m1})
      \Rightarrow
      (\ref{Y:suff:prp:monic:eq:SS_1}).
    \)
  \end{itemize}
  Here, \(
    (\ref{Y:suff:prp:monic:eq:SS_1})
  \) is given by
  \begin{align}
    \label{Y:suff:prp:monic:eq:SS_1}
    S^2=1_{A\otimes A\otimes A}.
  \end{align}
\end{prp}

\begin{proof}
  By \(
    (\ref{Y:suff:prp:basic:eq1:m1S_1m})
  \) and \(
    (\ref{Y:suff:prp:basic:eq3:1mS_m1})
  \),
  \begin{align*}
    (m\otimes1_A)S^2=(1_A\otimes m)S=(m\otimes1_A);\\
    (1_A\otimes m)S^2=(m\otimes1_A)S=(1_A\otimes m).
  \end{align*}
  By $(m\otimes1_A,1_A\otimes m)$ being monic, the claim holds.
\end{proof}

\begin{prp}
  \label{Y:suff:prp:ass}
  If $(A,m)$ is associative, then the following holds:
  \begin{itemize}
    \item \(
      (\ref{Y:suff:prp:ass:eq1:1mM1_M1m}),
      (\ref{Y:suff:prp:ass:eq2:m11M_Mm1})
    \);
    \item \(
      (\ref{Y:suff:prp:ass:eq3:ms_m})
      \Rightarrow
      (\ref{Y:suff:prp:ass:eq4:mM_m1m}),
      (\ref{Y:suff:prp:ass:eq5:mM_mm1}).
    \)
  \end{itemize}
  Here, \(
    (\ref{Y:suff:prp:ass:eq1:1mM1_M1m}),
    (\ref{Y:suff:prp:ass:eq2:m11M_Mm1}),
    (\ref{Y:suff:prp:ass:eq3:ms_m}),
    (\ref{Y:suff:prp:ass:eq4:mM_m1m}),
  \) and \(
    (\ref{Y:suff:prp:ass:eq5:mM_mm1})
  \) are given by
  \begin{align}
    & \label{Y:suff:prp:ass:eq1:1mM1_M1m}
    (1_A\otimes m)(M^l\otimes1_A)=M^l(1_{A\otimes A}\otimes m),\\
    & \label{Y:suff:prp:ass:eq2:m11M_Mm1}
    (m\otimes1_A)(1_A\otimes M^r)=M^r(m\otimes1_{A\otimes A}),\\
    & \label{Y:suff:prp:ass:eq3:ms_m}
    m\sigma=m,\\
    & \label{Y:suff:prp:ass:eq4:mM_m1m}
    mM^l=m(1_A\otimes m),\\
    & \label{Y:suff:prp:ass:eq5:mM_mm1}
    mM^r=m(m\otimes1_A).
  \end{align}
\end{prp}

\begin{proof}
  By the associativity of $(A,m)$, we get \(
    (\ref{Y:suff:prp:ass:eq1:1mM1_M1m})
  \):
  \begin{align*}
    (1_A\otimes m)(M^l\otimes1_A)
    =
    (1_A\otimes m)(1_{A\otimes A}\otimes m)(\sigma\otimes1_{A\otimes A})
    =
    M^l(1_{A\otimes A}\otimes m).
  \end{align*}
  
  By the associativity of $(A,m)$ and \(
    (\ref{Y:suff:prp:ass:eq3:ms_m})
  \), we get \(
    (\ref{Y:suff:prp:ass:eq4:mM_m1m})
  \):
  \begin{align*}
    mM^l
    =
    m(m\otimes1_A)(\sigma\otimes1_A)
    =
    m(1_A\otimes m).
  \end{align*}

  Similarly, we get \(
    (\ref{Y:suff:prp:ass:eq2:m11M_Mm1})
  \) and \(
    (\ref{Y:suff:prp:ass:eq5:mM_mm1})
  \).
\end{proof}

\begin{prp}
  \label{Y:suff:prp:unital}
  If $(A,m,\eta)$ is left-unital, then the following holds:
  \begin{itemize}
    \item \(
      (\ref{Y:suff:prp:unital:eq1:Mrdl_s});
    \)
    \item \(
      (\ref{Y:suff:prp:basic:eq3:1mS_m1})
      \Rightarrow
      (\ref{Y:suff:prp:unital:eq2:1mD_1}).
    \)
  \end{itemize}
  Moreover, if $(A,m,\eta)$ is right-unital, then the following holds:
  \begin{itemize}
    \item \(
      (\ref{Y:suff:prp:unital:eq3:Mldr_s});
    \)
    \item \(
      (\ref{Y:suff:prp:basic:eq1:m1S_1m})
      \Rightarrow
      (\ref{Y:suff:prp:unital:eq4:m1D_1}).
    \)
  \end{itemize}
  Here, \(
    (\ref{Y:suff:prp:unital:eq1:Mrdl_s}),
    (\ref{Y:suff:prp:unital:eq3:Mldr_s}),
    (\ref{Y:suff:prp:unital:eq2:1mD_1}),
  \) and \(
    (\ref{Y:suff:prp:unital:eq4:m1D_1})
  \) are given by
  \begin{align}
    & \label{Y:suff:prp:unital:eq1:Mrdl_s}
    M^r(\delta^l_A\otimes1_A)=\sigma,\\
    & \label{Y:suff:prp:unital:eq2:1mD_1}
    (1_A\otimes m)\Delta^l=1_{A\otimes A},\\
    & \label{Y:suff:prp:unital:eq3:Mldr_s}
    M^l(1_A\otimes\delta^r_A)=\sigma,\\
    & \label{Y:suff:prp:unital:eq4:m1D_1}
    (m\otimes1_A)\Delta^r=1_{A\otimes A}.
  \end{align}
\end{prp}

\begin{proof}
  By Proposition \(
    \ref{cat:prp:dlr}
  \), the naturality of $\delta^l$, and the left-unitality of $(A,m,\eta)$, we get \(
    (\ref{Y:suff:prp:unital:eq1:Mrdl_s})
  \):
  \begin{align*}
    (m\otimes1_A)(1_A\otimes\sigma)\delta^l_{A\otimes A}
    =
    (m\otimes1_A)\delta^l_{A\otimes A}\sigma
    =
    (m\otimes1_A)(\delta^l_A\otimes1_A)\sigma
    =
    \sigma.
  \end{align*}
  Moreover, by \(
    (\ref{Y:suff:prp:basic:eq3:1mS_m1})
  \) and the left-unitality of $(A,m,\eta)$, we get \(
    (\ref{Y:suff:prp:unital:eq2:1mD_1})
  \):
  \begin{align*}
    (1_A\otimes m)S(\delta^l_A\otimes1_A)
    =
    (m\otimes1_A)(\delta^l_A\otimes1_A)
    =
    1_{A\otimes A}.
  \end{align*}

  Similarly, we get \(
    (\ref{Y:suff:prp:unital:eq3:Mldr_s})
  \) and \(
    (\ref{Y:suff:prp:unital:eq4:m1D_1})
  \).
\end{proof}

\begin{dfn}[Weak braided]
  We call $(A,m,\sigma)$
  \begin{itemize}
    \item left weak braided iff \(
      (m\otimes1_A)\phi=m\otimes1_A
      \Rightarrow
      (1_A\otimes m)(\sigma\otimes1_A)(1_A\otimes\sigma)\phi
      =
      (1_A\otimes m)(\sigma\otimes1_A)(1_A\otimes\sigma)
      (\forall \phi\colon A^{\otimes3}\to A^{\otimes3});
    \)
    \item right weak braided iff \(
      (1_A\otimes m)\phi=1_A\otimes m
      \Rightarrow
      (m\otimes1_A)(1_A\otimes\sigma)(\sigma\otimes1_A)\phi
      =
      (m\otimes1_A)(1_A\otimes\sigma)(\sigma\otimes1_A)
      (\forall \phi\colon A^{\otimes3}\to A^{\otimes3});
    \)
    \item weak braided iff left and right weak braided.
  \end{itemize}
\end{dfn}

\begin{rem}
  \label{Y:suff:rem}
  Definitions of weak braidedness are weaker forms of braidedness.
  Actually, for an object $A$ with morphisms $m$ and $\sigma$, braidedness is often defined using the following equations:
  \begin{align}
    & \label{Y:suff:rem:eq1}
    (1_A\otimes m)(\sigma\otimes1_A)(1_A\otimes\sigma)=\sigma(m\otimes 1_A);\\
    & \label{Y:suff:rem:eq2}
    (m\otimes 1_A)(1_A\otimes\sigma)(\sigma\otimes1_A)=\sigma(1_A\otimes m).
  \end{align}
  We can easily check that \(
    (\ref{Y:suff:rem:eq1})
  \) and \(
    (\ref{Y:suff:rem:eq2})
  \) yield left and right weak braidedness of $(A,m,\sigma)$, respectively.
\end{rem}

Theorem \(
  \ref{Y:suff:thm:YBM}
\) is the main theorem of this section.

\begin{thm}
  \label{Y:suff:thm:YBM}
  Let $(m\otimes1,1\otimes m)$ be monic.
  If one of the following cases holds, then $\sigma$ is a Yang-Baxter morphism.
  \begin{enumerate}
    \item \label{Y:suff:thm:YBM:case1:C}
    $(A,m,\sigma)$ is weak braided, and morphisms $m$ and $\sigma$ satisfy \(
      (\ref{Y:suff:prp:ass:eq3:ms_m})
    \);
    \item \label{Y:suff:thm:YBM:case2:L}
    $(A,m,\eta)$ is a monoid, $(A,m,\sigma)$ left weak braided, and morphisms $m,\eta,\sigma,$ and $S$ satisfy \(
      (\ref{Y:suff:prp:ass:eq3:ms_m}),
      (\ref{Y:suff:prp:basic:eq1:m1S_1m}),
      (\ref{Y:suff:prp:basic:eq3:1mS_m1}),
      (\ref{Y:suff:thm:YBM:eq1:(D1)S_1D}),
      (\ref{Y:suff:thm:YBM:eq2:(1D)S_D1}),
      (\ref{Y:suff:thm:YBM:eq3:MDl_1}),
      (\ref{Y:suff:thm:YBM:eq4:MDr_1}),
    \) and
    \begin{align}
      & \label{Y:suff:thm:YBM:eq5:M(MS1)_MS(1M)}
      M^r(M^lS\otimes1_A)=M^lS(1_A\otimes M^r),
    \end{align}

    \item \label{Y:suff:thm:YBM:case3:R}
    $(A,m,\eta)$ is a monoid, $(A,m,\sigma)$ right weak braided, and morphisms $m,\eta,\sigma,$ and $S$ satisfy \(
      (\ref{Y:suff:prp:ass:eq3:ms_m}),
      (\ref{Y:suff:prp:basic:eq1:m1S_1m}),
      (\ref{Y:suff:prp:basic:eq3:1mS_m1}),
      (\ref{Y:suff:thm:YBM:eq1:(D1)S_1D}),
      (\ref{Y:suff:thm:YBM:eq2:(1D)S_D1}),
      (\ref{Y:suff:thm:YBM:eq3:MDl_1}),
      (\ref{Y:suff:thm:YBM:eq4:MDr_1}),
    \) and
    \begin{align}
      & \label{Y:suff:thm:YBM:eq6:MS(M1)_M(1MS)}
      M^rS(M^l\otimes1_A)=M^l(1_A\otimes M^rS).
    \end{align}
  \end{enumerate}
  Here, \(
    (\ref{Y:suff:thm:YBM:eq1:(D1)S_1D}),
    (\ref{Y:suff:thm:YBM:eq2:(1D)S_D1}),
    (\ref{Y:suff:thm:YBM:eq3:MDl_1}),
  \) and \(
    (\ref{Y:suff:thm:YBM:eq4:MDr_1})
  \) are given by
  \begin{align}
    & \label{Y:suff:thm:YBM:eq1:(D1)S_1D}
    (\Delta^r\otimes1_A)S=1_A\otimes\Delta^l,\\
    & \label{Y:suff:thm:YBM:eq2:(1D)S_D1}
    (1_A\otimes\Delta^l)S=\Delta^r\otimes1_A,\\
    & \label{Y:suff:thm:YBM:eq3:MDl_1}
    M^l\Delta^l=1_{A\otimes A},\\
    & \label{Y:suff:thm:YBM:eq4:MDr_1}
    M^r\Delta^r=1_{A\otimes A}.
  \end{align}
\end{thm}

Remark that \(
  (\ref{Y:suff:thm:YBM:eq1:(D1)S_1D})
\) and \(
  (\ref{Y:suff:thm:YBM:eq2:(1D)S_D1})
\) are equivalent conditions under \(
  (\ref{Y:suff:prp:monic:eq:SS_1})
\).

We will show Lemma \(
  \ref{Y:suff:lem:TT}
\) for the proof of Theorem \(
  \ref{Y:suff:thm:YBM}
\).

\begin{lem}
  \label{Y:suff:lem:TT}
  Let $(m\otimes1_A,1_A\otimes m)$ be monic.
  If $(A,m,\eta)$ is a monoid, then
  \begin{itemize}
    \item \(
      (\ref{Y:suff:prp:basic:eq1:m1S_1m}),
      (\ref{Y:suff:prp:basic:eq3:1mS_m1}),
      (\ref{Y:suff:prp:ass:eq3:ms_m})
      \Rightarrow
      (\ref{Y:suff:lem:TT:eq1:TTd1_d1s}),
      (\ref{Y:suff:lem:TT:eq2:TT1d_1ds}).
    \)
  \end{itemize}
  Here, \(
    (\ref{Y:suff:lem:TT:eq1:TTd1_d1s})
  \) and \(
    (\ref{Y:suff:lem:TT:eq2:TT1d_1ds})
  \) are given by
  \begin{align}
    & \label{Y:suff:lem:TT:eq1:TTd1_d1s}
    T^{lr}T^{rl}(\delta^r_A\otimes1_A)
    =
    (\delta^r_A\otimes1_A)\sigma,\\
    & \label{Y:suff:lem:TT:eq2:TT1d_1ds}
    T^{rl}T^{lr}(1_A\otimes\delta^l_A)
    =
    (1_A\otimes\delta^l_A)\sigma,
  \end{align}
  and $T^{rl},T^{lr}\colon A^{\otimes3}\to A^{\otimes3}$ are defined by
  \begin{align*}
    T^{rl}\coloneq (1_A\otimes M^r)(\Delta^l\otimes1_A);\quad
    T^{lr}\coloneq (M^l\otimes1_A)(1_A\otimes\Delta^r).
  \end{align*}
\end{lem}

\begin{proof}
  By Proposition \(
    \ref{Y:suff:prp:basic},
    \ref{Y:suff:prp:ass},
  \) and \(
    \ref{Y:suff:prp:unital}
  \), we get \(
    (\ref{Y:suff:prp:basic:eq2:m11D1_SDm1}),
    (\ref{Y:suff:prp:basic:eq4:11m1D_SD1m}),
    (\ref{Y:suff:prp:ass:eq1:1mM1_M1m}),
    (\ref{Y:suff:prp:ass:eq2:m11M_Mm1}),
    (\ref{Y:suff:prp:ass:eq4:mM_m1m}),
    (\ref{Y:suff:prp:ass:eq5:mM_mm1}),
    (\ref{Y:suff:prp:unital:eq1:Mrdl_s}),
    (\ref{Y:suff:prp:unital:eq2:1mD_1}),
    (\ref{Y:suff:prp:unital:eq3:Mldr_s}),
  \) and \(
    (\ref{Y:suff:prp:unital:eq4:m1D_1})
  \).
  Using these equations, we get
  \begin{align*}
    & (m\otimes 1_A)T^{lr}=(m\otimes 1_A);\\
    & (m\otimes 1_A)T^{rl}=\sigma(m\otimes 1_A);\\
    & (1_A\otimes m)T^{lr}=\sigma(1_A\otimes m);\\
    & (1_A\otimes m)T^{rl}=(1_A\otimes m).
  \end{align*}
  By the above equations,
  \begin{align*}
    &
    (m\otimes1_A)T^{lr}T^{rl}(\delta^r\otimes1_A)
    =
    \sigma
    =
    (m\otimes1_A)(\delta^r\otimes1_A)\sigma;\\
    &
    (1_A\otimes m)T^{lr}T^{rl}(\delta^r\otimes1_A)
    =
    \sigma
    =
    (1_A\otimes m)(\delta^r\otimes1_A)\sigma;\\
    &
    (m\otimes1_A)T^{rl}T^{lr}(1_A\otimes\delta^l)
    =
    \sigma
    =
    (m\otimes1_A)(1_A\otimes\delta^l)\sigma;\\
    &
    (1_A\otimes m)T^{rl}T^{lr}(1_A\otimes\delta^l)
    =
    \sigma
    =
    (1_A\otimes m)(1_A\otimes\delta^l)\sigma.
  \end{align*}
  Since $(m\otimes1_A,1_A\otimes m)$ is monic, we get \(
    (\ref{Y:suff:lem:TT:eq1:TTd1_d1s})
  \) and \(
    (\ref{Y:suff:lem:TT:eq2:TT1d_1ds})
  \).
\end{proof}

\begin{proof}[Proof of Theorem $\ref{Y:suff:thm:YBM}$]
  Since \(
    (\ref{Y:suff:prp:ass:eq3:ms_m})
  \) and $(m\otimes1_A,1_A\otimes m)$ being monic, it suffices to show
  \begin{align}
      & \label{Y:suff:thm:YBM:pf:eq1}
      (m\otimes 1_A)(1_A\otimes\sigma)(\sigma\otimes1_A)(1_A\otimes\sigma)
      =
      (m\otimes1_A)(1_A\otimes\sigma)(\sigma\otimes1_A);\\
      & \label{Y:suff:thm:YBM:pf:eq2}
      (1_A\otimes m)(\sigma\otimes1_A)(1_A\otimes\sigma)(\sigma\otimes1_A)
      =
      (1_A\otimes m)(\sigma\otimes1_A)(1_A\otimes\sigma).
  \end{align}

  \begin{enumerate}
    \item By \(
      (\ref{Y:suff:prp:ass:eq3:ms_m})
    \), we get \(
      (1_A\otimes m)(1_A\otimes\sigma)=1_A\otimes m
    \) and \(
      (m\otimes1_A)(\sigma\otimes1_A)=m\otimes1_A
    \).
    From these equations and $(A,m,\sigma)$ being weak braided, we get \(
      (\ref{Y:suff:thm:YBM:pf:eq1})
    \) and \(
      (\ref{Y:suff:thm:YBM:pf:eq2})
    \).

    \item We get \(
      (\ref{Y:suff:prp:monic:eq:SS_1}),
      (\ref{Y:suff:prp:unital:eq3:Mldr_s}),
    \) and \(
      (\ref{Y:suff:prp:unital:eq4:m1D_1})
    \) by Proposition \(
      \ref{Y:suff:prp:monic}
    \) and \(
      \ref{Y:suff:prp:unital}
    \).

    We will show \(
      (\ref{Y:suff:thm:YBM:pf:eq1})
    \).
    By \(
      (\ref{Y:suff:lem:TT:eq1:TTd1_d1s})
    \) of Lemma $\ref{Y:suff:lem:TT}$, we get
    \begin{align}
      \label{Y:suff:thm:YBM:pf:eq3}
      \begin{split}
        &
        M^r(M^l\otimes1_A)(1_A\otimes\delta^r_A\otimes1_A)(1_A\otimes\sigma)\\
        =&
        M^r(M^l\otimes1_A)(1_A\otimes M^l\otimes1_A)(1_{A\otimes A}\otimes\Delta^rM^r)(1_A\otimes\Delta^l\delta^r_A\otimes1_A).
      \end{split}
    \end{align}
    By \(
      (\ref{Y:suff:prp:unital:eq3:Mldr_s})
    \), the LHS of \(
      (\ref{Y:suff:thm:YBM:pf:eq3})
    \) is equal to the LHS of \(
      (\ref{Y:suff:thm:YBM:pf:eq1})
    \).
    Therefore, we will show that the RHS of \(
      (\ref{Y:suff:thm:YBM:pf:eq3})
    \) is equal to the RHS of \(
      (\ref{Y:suff:thm:YBM:pf:eq1})
    \).

    From the associativity of $(A,m)$, we get
    \begin{align}
      \label{Y:suff:thm:YBM:pf:eq4}
      M^l(1_A\otimes M^l)
      =
      (1_A\otimes m)((1_A\otimes m)(\sigma\otimes1_A)(1_A\otimes\sigma)\otimes1_A).
    \end{align}
    Moreover, we get $(m\otimes1_A)\Delta^r(m\otimes1_A)=m\otimes1_A$ by \(
      (\ref{Y:suff:prp:unital:eq4:m1D_1})
    \).
    Since $(A,m,\sigma)$ is left weak braided,
    \begin{align}
      \label{Y:suff:thm:YBM:pf:eq5}
      (1_A\otimes m)(\sigma\otimes1_A)(1_A\otimes\sigma)
      =
      (1_A\otimes m)(\sigma\otimes1_A)(1_A\otimes\sigma)\Delta^r(m\otimes1_A)
    \end{align}
    From \(
      (\ref{Y:suff:thm:YBM:pf:eq4}),
      (\ref{Y:suff:thm:YBM:pf:eq5}),
      (\ref{Y:suff:thm:YBM:eq2:(1D)S_D1}),
    \) and \(
      (\ref{Y:suff:thm:YBM:eq3:MDl_1})
    \), the following hold:
    \begin{align*}
      M^l(1_A\otimes M^l)
      =
      M^lS(m\otimes1_{A\otimes A}).
    \end{align*}
    By this equation, the RHS of \(
      (\ref{Y:suff:thm:YBM:pf:eq3})
    \) is equal to
    \begin{align*}
      M^r(M^lS\otimes1_A)(m\otimes\Delta^rM^r)(1_A\otimes\Delta^l\delta^r_A\otimes1_A).
    \end{align*}
    By \(
      (\ref{Y:suff:thm:YBM:eq5:M(MS1)_MS(1M)}),
      (\ref{Y:suff:thm:YBM:eq4:MDr_1}),
      (\ref{Y:suff:thm:YBM:eq1:(D1)S_1D}),
    \) and \(
      (\ref{Y:suff:prp:unital:eq4:m1D_1})
    \), the above formula is the same as
    \begin{align*}
      M^lS(1_A\otimes M^r)(S\otimes1_A)(1_A\otimes\delta^r_A\otimes1_A).
    \end{align*}
    By \(
      (\ref{Y:suff:thm:YBM:eq5:M(MS1)_MS(1M)}),
      (\ref{Y:suff:prp:monic:eq:SS_1})
    \) and \(
      (\ref{Y:suff:prp:unital:eq3:Mldr_s})
    \), this formula is equal to \(
      M^r(\sigma\otimes1_A)
    \). This is the RHS of \(
      (\ref{Y:suff:thm:YBM:pf:eq1})
    \) itself.
    Therefore, we get $(\ref{Y:suff:thm:YBM:pf:eq1})$.

    Similarly to the proof of Case \(
      \ref{Y:suff:thm:YBM:case1:C}
    \), we can show \(
      (\ref{Y:suff:thm:YBM:pf:eq2})
    \).

    \item Similarly to the proof of \(
      (\ref{Y:suff:thm:YBM:pf:eq1})
    \) in Case \(
      \ref{Y:suff:thm:YBM:case1:C}
    \) and \(
      \ref{Y:suff:thm:YBM:case2:L}
    \), we can show \(
      (\ref{Y:suff:thm:YBM:pf:eq1})
    \) and \(
      (\ref{Y:suff:thm:YBM:pf:eq2})
    \), respectively.
  \end{enumerate}
\end{proof}

\subsection{Examples in $\Set$}
\label{Y:set}

In this subsection, let a tensor category $\C$ be $\Set\coloneq(\Set,\times,I_{\Set}\coloneq\{\bullet\},\alpha,l,r)$, $A$ an object of $\Set$, and $(A,\cdot,e_A)$ a group.
For simplicity, we omit the product symbol $\cdot$.

We take morphisms $\sigma,m,\eta,$ and $S$ as
\begin{itemize}
  \item $\sigma\colon A\times A\to A\times A$,
  \item $m   \colon A\times A\to A$,
  \item $\eta\colon I_{\Set} \to A$,
  \item $S   \colon A^{3}    \to A^{3}$.
\end{itemize}

The following Yang-Baxter morphisms are mentioned in~\cite{Wada1992},~\cite{Ito2013}, and~\cite[Section 8]{ColazzoEtAl2026}.

\begin{prp}
  \label{Y:set:prp:YBM}
  If a morphism $\sigma$ is one of the following cases $(a,b\in A)$:
  \begin{enumerate}
    \item \label{Y:set:prp:YBM:case1}
    $\sigma(a,b)=(f(b),f(b)\inv ab)$, here, $f\colon A\to A$ is a endomorphism,
    \item \label{Y:set:prp:YBM:case2}
    $\sigma(a,b)=(abf(a)\inv,f(a))$, here, $f\colon A\to A$ is a endomorphism
    \item \label{Y:set:prp:YBM:case3}
    $\sigma(a,b)=(b\inv,bab)$,
    \item \label{Y:set:prp:YBM:case4}
    $\sigma(a,b)=(ab\inv a\inv,ab^2)$,
    \item \label{Y:set:prp:YBM:case5}
    $\sigma(a,b)=(aba,a\inv)$,
    \item \label{Y:set:prp:YBM:case6}
    $\sigma(a,b)=(a^2b,b\inv a\inv b)$,
    \item \label{Y:set:prp:YBM:case7}
    $\sigma(a,b)=(b,bab\inv)$,
    \item \label{Y:set:prp:YBM:case8}
    $\sigma(a,b)=(a\inv ba,a)$,
    \item \label{Y:set:prp:YBM:case9}
    $\sigma(a,b)=(a\inv b\inv a,b^2a)$,
    \item \label{Y:set:prp:YBM:case10}
    $\sigma(a,b)=(ba^2,ba\inv b\inv)$,
  \end{enumerate}
  then $\sigma$ is a Yang-Baxter morphism on $A\times A$.
\end{prp}

We will show Proposition \(
  \ref{Y:set:prp:mon}
\) for the proof of Proposition \(
  \ref{Y:set:prp:YBM}
\).

\begin{prp}
  \label{Y:set:prp:mon}
  We define morphisms $m,\eta,$ and $S$ by one of the following cases $(a,b,c\in A)$:
  \begin{enumerate}
    \item \label{Y:set:prp:mon:case1}
    $m(a,b)=ab,\quad \eta(\bullet)=e_A,\quad S(a,b,c)=(ab,b\inv,bc)$,
    \item \label{Y:set:prp:mon:case2}
    $m(a,b)=ba,\quad \eta(\bullet)=e_A,\quad S(a,b,c)=(ba,b\inv,cb)$.
  \end{enumerate}
  Then, 
  \begin{itemize}
    \item $(m\times1_A,1_A\times m)$ is monic;
    \item $(A,m,\eta)$ is a monoid;
    \item \(
      (\ref{Y:suff:prp:basic:eq1:m1S_1m}),
      (\ref{Y:suff:prp:basic:eq3:1mS_m1}),
      (\ref{Y:suff:thm:YBM:eq1:(D1)S_1D}),
    \) and \(
      (\ref{Y:suff:thm:YBM:eq2:(1D)S_D1})
    \) hold.
  \end{itemize}
\end{prp}

\begin{proof}
  We will show the claims in Case \(
    \ref{Y:set:prp:mon:case1}
  \).
  Let $a,b,c\in A$.

  For morphisms $\phi,\psi\colon A^3\to A^3$, we assume that $(m\times1_A)\phi=(m\times1_A)\psi$ and $(1_A\times m)\phi=(1_A\times m)\psi$:
  \begin{align*}
    (a_\phi b_\phi,c_\phi)=(m  \times1_A)\phi(a,b,c)=( m \times1_A)\psi(a,b,c)=(a_\psi b_\psi,c_\psi);\\
    (a_\phi,b_\phi c_\phi)=(1_A\times m )\phi(a,b,c)=(1_A\times m )\psi(a,b,c)=(a_\psi,b_\psi c_\psi).
  \end{align*}
  Here, \(
    \phi(a,b,c)=(a_\phi,b_\phi,c_\phi)
  \) and \(
    \psi(a,b,c)=(a_\psi,b_\psi,c_\psi)
  \).
  By above equations, we get $a_\phi b_\phi=a_\psi b_\psi,a_\phi=a_\psi,c_\phi=c_\psi,b_\phi c_\phi=b_\psi c_\psi,$ and $b_\phi=b_\psi$.
  Therefore, $(m\times 1_A,1_A\times m)$ is monic.

  We can easily show that $(A,m,\eta)$ is a monoid:
  \begin{align*}
    & m(m\times 1_A)(a,b,c) = abc = m(1_A\times m)(a,b,c);\\
    & m(\eta\times 1_A)(\bullet,a) = a = l_A(\bullet,a);\\
    & m(1_A\times \eta)(a,\bullet) = a = r_A(\bullet,a).
  \end{align*}

  We get \(
    (\ref{Y:suff:prp:basic:eq1:m1S_1m})
  \) and \(
    (\ref{Y:suff:thm:YBM:eq1:(D1)S_1D})
  \):
  \begin{align*}
    &
    (m\times1_A)S(a,b,c)
    =
    (a,bc)
    =
    (1_A\times m)(a,b,c);\\
    &
    (\Delta^r\times1_A)S(a,b,c)
    =
    (a,b,b\inv,bc)
    =
    (1_A\times\Delta^l)(a,b,c).
  \end{align*}
  We can similarly get \(
    (\ref{Y:suff:prp:basic:eq3:1mS_m1})
  \) and \(
    (\ref{Y:suff:thm:YBM:eq2:(1D)S_D1})
  \).

  Similarly, we can show the claims in Case \(
    \ref{Y:set:prp:mon:case2}
  \).
\end{proof}

We will show Proposition \(
  \ref{Y:set:prp:YBM}
\).

\begin{proof}[Proof of Proposition $\ref{Y:set:prp:YBM}$]
  Let $a,b,c,d\in A$.

  We will show that $\sigma$ is a Yang-Baxter morphism in Case \(
    \ref{Y:set:prp:YBM:case1},
    \ref{Y:set:prp:YBM:case2},
    \ref{Y:set:prp:YBM:case3},
    \ref{Y:set:prp:YBM:case4},
    \ref{Y:set:prp:YBM:case5},
  \) and \(
    \ref{Y:set:prp:YBM:case6},
  \)
  We define morphisms $m,\eta,$ and $S$ by Case \(
    \ref{Y:set:prp:mon:case1}
  \) in Proposition \(
    \ref{Y:set:prp:mon}
  \).
  By Proposition \(
    \ref{Y:set:prp:mon}
  \), $(m\times 1_A,1_A\times m)$ is monic, $(A,m,\eta)$ a monoid, and \(
    (\ref{Y:suff:prp:basic:eq1:m1S_1m}),
    (\ref{Y:suff:prp:basic:eq3:1mS_m1}),
    (\ref{Y:suff:thm:YBM:eq1:(D1)S_1D}),
  \) and \(
    (\ref{Y:suff:thm:YBM:eq2:(1D)S_D1})
  \) hold.
  In addition, we can easily show that $\sigma$ and $m$ satisfies \(
    (\ref{Y:suff:prp:ass:eq3:ms_m})
  \).

  Firstly, we will show that $(A,m,\sigma)$ is left weak braided in Case \(
    \ref{Y:set:prp:YBM:case1},
    \ref{Y:set:prp:YBM:case2},
    \ref{Y:set:prp:YBM:case3},
  \) and \(
    \ref{Y:set:prp:YBM:case4}
  \).
  For a morphism $\phi\colon A^3\to A^3$, we define $a_\phi,b_\phi,c_\phi\in A$ by $\phi(a,b,c)=(a_\phi,b_\phi,c_\phi)$.
  We assume that $\phi$ satisfies $(m\times1_A)\phi=m\times1_A$:
  \begin{align*}
    &
    (m\times1_A)\phi(a,b,c)
    =
    (a_\phi b_\phi,c_\phi);\\
    &
    (m\times1_A)(a,b,c)
    =
    (ab,c).
  \end{align*}
  Therefore \(
    a_\phi b_\phi=ab
  \) and \(
    c_\phi=c
  \).
  By these equations, we get $(A,m,\sigma)$ being left weak braided in Case \(
    \ref{Y:set:prp:YBM:case1},
    \ref{Y:set:prp:YBM:case2},
    \ref{Y:set:prp:YBM:case3},
  \) and \(
    \ref{Y:set:prp:YBM:case4}
  \): For example, in Case \(
    \ref{Y:set:prp:YBM:case1}
  \),
  \begin{align*}
    &
    (1_A\times m)(\sigma\times1_A)(1_A\times\sigma)\phi(a,b,c)
    =
    (f^2(c_\phi),f^2(c_\phi)\inv a_\phi b_\phi c_\phi);\\
    &
    (1_A\times m)(\sigma\times1_A)(1_A\times\sigma)(a,b,c)
    =
    (f^2(c),f^2(c)\inv abc).
  \end{align*}
  Similarly, we can show that $(A,m,\sigma)$ is right weak braided in Case \(
    \ref{Y:set:prp:YBM:case1},
    \ref{Y:set:prp:YBM:case2},
    \ref{Y:set:prp:YBM:case5},
  \) and \(
    \ref{Y:set:prp:YBM:case6}
  \).

  Secondly, we can show \(
    (\ref{Y:suff:thm:YBM:eq3:MDl_1})
  \) and \(
    (\ref{Y:suff:thm:YBM:eq4:MDr_1})
  \) in Case \(
    \ref{Y:set:prp:YBM:case3},
    \ref{Y:set:prp:YBM:case4},
    \ref{Y:set:prp:YBM:case5},
  \) and \(
    \ref{Y:set:prp:YBM:case6}
  \):
  \begin{align*}
    &
    M^l\Delta^l(a,b)
    =
    (1_A\times m)(\sigma(a,a\inv),ab)
    =
    (1_A\times m)(a,a\inv,ab)
    =
    (a,b);\\
    &
    M^r\Delta^r(a,b)
    =
    (m\times 1_A)(ab,\sigma(b\inv,b))
    =
    (m\times 1_A)(ab, b\inv, b)
    =
    (a,b).
  \end{align*}

  Lastly, we get \(
    (\ref{Y:suff:thm:YBM:eq5:M(MS1)_MS(1M)})
  \) in Case \(
    \ref{Y:set:prp:YBM:case3}
  \) and \(
    \ref{Y:set:prp:YBM:case4}
  \):
  \begin{align*}
    &
    M^r(M^lS\times1_A)(a,b,c,d)
    =
    (bd\inv, db\inv abcd)
    =
    M^lS(1_A\times M^r)(a,b,c,d),\\
    &
    M^r(M^lS\times1_A)(a,b,c,d)
    =
    (abcd\inv c\inv a\inv,acd^2)
    =
    M^lS(1_A\times M^r)(a,b,c,d),
  \end{align*}
  and \(
    (\ref{Y:suff:thm:YBM:eq6:MS(M1)_M(1MS)})
  \) in Case \(
    \ref{Y:set:prp:YBM:case5}
  \) and \(
    \ref{Y:set:prp:YBM:case6}
  \):
  \begin{align*}
    &
    M^rS(M^l\times1_A)(a,b,c,d)
    =
    (abcdc\inv a,a\inv c)
    =
    M^l(1_A\times M^rS)(a,b,c,d),\\
    &
    M^rS(M^l\times1_A)(a,b,c,d)
    =
    (a^2bd,d\inv b\inv a\inv bcd)
    =
    M^l(1_A\times M^rS)(a,b,c,d).
  \end{align*}

  In conclusion, we can show that $\sigma$ in Case \(
    \ref{Y:set:prp:YBM:case1},
    \ref{Y:set:prp:YBM:case2},
    \ref{Y:set:prp:YBM:case3},
    \ref{Y:set:prp:YBM:case4},
    \ref{Y:set:prp:YBM:case5},
  \) and \(
    \ref{Y:set:prp:YBM:case6}
  \) are Yang-Baxter morphisms:
  \begin{itemize}
    \item $\sigma$ in Case \(
      \ref{Y:set:prp:YBM:case1}
    \) and \(
      \ref{Y:set:prp:YBM:case2}
    \) are Yang-Baxter morphisms by Case \(
      \ref{Y:suff:thm:YBM:case1:C}
    \) of Theorem \(
      \ref{Y:suff:thm:YBM}
    \);
    \item $\sigma$ in Case \(
      \ref{Y:set:prp:YBM:case3}
    \) and \(
      \ref{Y:set:prp:YBM:case4}
    \) are Yang-Baxter morphisms by Case \(
      \ref{Y:suff:thm:YBM:case2:L}
    \) of Theorem \(
      \ref{Y:suff:thm:YBM}
    \);
    \item $\sigma$ in Case \(
      \ref{Y:set:prp:YBM:case5}
    \) and \(
      \ref{Y:set:prp:YBM:case6}
    \) are Yang-Baxter morphisms by Case \(
      \ref{Y:suff:thm:YBM:case3:R}
    \) of Theorem \(
      \ref{Y:suff:thm:YBM}
    \).
  \end{itemize}

  Using morphisms $m,\eta,$ and $S$ defined by Case \(
    \ref{Y:set:prp:mon:case2}
  \) in Proposition \(
    \ref{Y:set:prp:mon}
  \), similarly to the above proof, we can show that $\sigma$ in Case \(
    \ref{Y:set:prp:YBM:case7},
    \ref{Y:set:prp:YBM:case8},
    \ref{Y:set:prp:YBM:case9},
  \) and \(
    \ref{Y:set:prp:YBM:case10}
  \) are Yang-Baxter morphisms:
  \begin{itemize}
    \item $\sigma$ in Case \(
      \ref{Y:set:prp:YBM:case7}
    \) and \(
      \ref{Y:set:prp:YBM:case8}
    \) are Yang-Baxter morphisms by Case \(
      \ref{Y:suff:thm:YBM:case1:C}
    \) of Theorem \(
      \ref{Y:suff:thm:YBM}
    \);
    \item $\sigma$ in Case \(
      \ref{Y:set:prp:YBM:case9}
    \) is a Yang-Baxter morphism by Case \(
      \ref{Y:suff:thm:YBM:case2:L}
    \) of Theorem \(
      \ref{Y:suff:thm:YBM}
    \);
    \item $\sigma$ in Case \(
      \ref{Y:set:prp:YBM:case10}
    \) is a Yang-Baxter morphism by Case \(
      \ref{Y:suff:thm:YBM:case3:R}
    \) of Theorem \(
      \ref{Y:suff:thm:YBM}
    \).
  \end{itemize}
\end{proof}

Proposition \(
  \ref{Y:set:prp:LR}
\) is for the proof of Lemma \(
  \ref{Y:quiv:lem:chi_psi_omega}
\) in the next subsection.
We can show it by basic calculations.

\begin{prp}
  \label{Y:set:prp:LR}
  For morphisms $\chi,\psi,\omega\colon A\times A\to A\times A$, we define maps $\chi_L,\chi_R,\psi_L,\psi_R,\omega_L,\omega_R\colon A\times A\to A$ as $(a,b\in A)$
  \begin{align*}
    & \chi(a,b)=(\chi_L(a,b),\chi_R(a,b)),\\
    & \psi(a,b)=(\psi_L(a,b),\psi_R(a,b)),\\
    & \omega(a,b)=(\omega_L(a,b),\omega_R(a,b)).
  \end{align*}
  Then, the following two conditions are equivalent:
  \begin{enumerate}
    \item The morphisms $\chi,\psi,\omega$ satisfy:
    \begin{align*}
      (\chi\times1_A)(1_A\times\psi)(\omega\times1_A)
      =
      (1_A\times\omega)(\psi\times1_A)(1_A\times\chi).
    \end{align*}
    \item For every $a,b,c\in A$,
    \begin{align*}
      &
      \chi_L(1_A\times\psi_L)(\omega_L\times\omega_R\times1_A)(a,b,a,b,c)
      =
      \psi_L(1_A\times\chi_L)(a,b,c),\\
      &
      \chi_R(1_A\times\psi_L)(\omega_L\times\omega_R\times1_A)(a,b,a,b,c)
      =
      \omega_L(\psi_R\times1_A)(1_A\times\chi_L\times\chi_R)(a,b,c,b,c),\\
      &
      \psi_R(\omega_R\times1_A)(a,b,c)
      =
      \omega_R(\psi_R\times1_A)(1_A\times\chi_L\times\chi_R)(a,b,c,b,c).
    \end{align*}
  \end{enumerate}
\end{prp}

\subsection{Examples in $\Ql$}
\label{Y:quiv}
For a nonempty set $\Lambda$, let a tensor category $\C$ be $\Ql\coloneq(\Ql,\otimes,I,\alpha,l,r)$.

We will define a functor $Q\colon \Set\to\Ql$.
For an object $X'\in\Set$, we define an object $Q(X')\in\Ql$ by
\begin{align*}
  Q(X')\coloneq \Lambda\times X'\times \Lambda,\quad
  \fs_{Q(X')}(\lambda,x,\mu)=\lambda,\quad
  \ft_{Q(X')}(\lambda,x,\mu)=\mu.
\end{align*}
For a morphism of $\Set$ $f\colon X'\to Y'$, we define a morphism of $\Ql$ $Q(f)\colon Q(X')\to Q(Y')$ by $Q(f)(\lambda,x,\mu) = (\lambda,f(x),\mu)$.

Let $X'_1,X'_2,\cdots,X'_n\in\Set$.
For simplicity, we write $(\lambda,x_1,\mu)\in Q(X'_1)$ as $\lambda\xrightarrow{x_1}\mu$ by using an arrow.
We also write $((\lambda,x_1,\mu),(\mu,x_2,\nu))\in Q(X'_1)\otimes Q(X'_2)$ as $\lambda\xrightarrow{x_1}\mu\xrightarrow{x_2}\nu$.
Similarly, we write elements of $Q(X'_1)\otimes Q(X'_2)\otimes\cdots\otimes Q(X'_n)$ as
\begin{align*}
  &
  \lambda_1\xrightarrow{x_1}
  \lambda_2\xrightarrow{x_2}
  \lambda_3\xrightarrow{x_3}
  \cdots\xrightarrow{x_{n-1}}
  \lambda_n\xrightarrow{x_n}
  \lambda_{n+1}\\
  \coloneq&
  (
    \lambda_1\xrightarrow{x_1}\lambda_2,
    \lambda_2\xrightarrow{x_2}\lambda_3,\cdots,
    \lambda_n\xrightarrow{x_n}\lambda_{n+1}
  )\\
  =&
  ((\lambda_1,x_1,\lambda_2),(\lambda_2,x_2,\lambda_3),\cdots,(\lambda_n,x_n,\lambda_{n+1})).
\end{align*}
Moreover, we write elements of the unit $I\in\Ql$ and the object $Q(I_{\Set})\in\Ql$ as
\begin{align*}
  \lambda\to\lambda
  \coloneq
  \lambda \in I,\quad
  \lambda\to\mu
  \coloneq
  (\lambda,\bullet,\mu)
  \in Q(I_{\Set}).
\end{align*}
For example, we write an element of $Q(X'_1)\otimes Q(I_{\Set})\otimes I\otimes Q(X'_2)$ as
\begin{align*}
  \lambda
  \xrightarrow{x_1}
  \mu
  \to
  \nu
  \to
  \nu
  \xrightarrow{x_2}
  \xi
  \coloneq
  (
    (\lambda,x_1,\mu),
    (\mu,\bullet,\nu),
    \nu,
    (\nu,x_2,\xi)
  ).
\end{align*}

In this subsection, let $A\coloneq Q(I_\Set)$.
For a ternary operation $\langle\cdot,\cdot,\cdot\rangle\colon\Lambda^3\to\Lambda$, we define morphisms $\sigma,m,\eta,$ and $S$ by
\begin{itemize}
  \item \(
    \sigma\colon A\otimes A\to A\otimes A,\quad
    \sigma(\lambda\rightarrow\mu\rightarrow\nu)
    =
    \lambda\rightarrow\langle\lambda,\mu,\nu\rangle\rightarrow\nu,
  \)
  \item \(
    m\colon A\otimes A\to A,\quad
    m(\lambda\rightarrow\mu\rightarrow\nu)
    =
    \lambda\rightarrow\nu,
  \)
  \item \(
    \eta\colon I_{\Ql}\to A,\quad
    \eta(\lambda\rightarrow\lambda)
    =
    \lambda\rightarrow\lambda,
  \)
  \item \(
    S\colon A^{\otimes3}\to A^{\otimes3},\quad
    S(\lambda\rightarrow\mu\rightarrow\nu\rightarrow\xi)
    =
    \lambda\rightarrow\nu\rightarrow\mu\rightarrow\xi.
  \)
\end{itemize}

Let $(\Lambda,*)$ be a group and $f,g\colon \Lambda\to\Lambda$ group endomorphisms of $(\Lambda,*)$.
For simplicity, we omit the composition symbol $\circ$ and the product symbol $*$: for example, $(fg)(\lambda)(fg)(\mu)\coloneq (f\circ g)(\lambda)*(f\circ g)(\mu),(\lambda,\mu\in\Lambda)$.
Moreover, we call a pair of group endomorphisms $(f,g)$ commuting iff $f\circ g=g\circ f$.

\begin{prp}
  \label{Y:quiv:prp:YBM}
  We assume that $(f,g)$ is a commuting pair.
  If the ternary operation $\langle\cdot,\cdot,\cdot\rangle$ is one of the following cases, then $\sigma$ is a Yang-Baxter morphism $(\lambda,\mu,\nu\in\Lambda)$.
  \begin{enumerate}
    \item \label{Y:quiv:prp:YBM:eq1}$
    \langle\lambda,\mu,\nu\rangle=f(\lambda)(fg)(\mu)^{-1}g(\nu)$,
    \item \label{Y:quiv:prp:YBM:eq2}$
    \langle\lambda,\mu,\nu\rangle=\lambda\nu\inv\mu$.
    \item \label{Y:quiv:prp:YBM:eq3}$
    \langle\lambda,\mu,\nu\rangle=\mu\lambda^{-1}\nu$,
    \item \label{Y:quiv:prp:YBM:eq4}$
    \langle\lambda,\mu,\nu\rangle=\mu\nu^{-1}\lambda$,
    \item \label{Y:quiv:prp:YBM:eq5}$
    \langle\lambda,\mu,\nu\rangle=\nu\lambda^{-1}\mu$,
    \item \label{Y:quiv:prp:YBM:eq6}$
    \langle\lambda,\mu,\nu\rangle=g(\nu)(fg)(\mu)^{-1}f(\lambda)$,
  \end{enumerate}
\end{prp}

Proposition \(
  \ref{Y:quiv:prp:YBM_com}
\) and Lemma \(
  \ref{Y:quiv:lem2:YBM_Y}
\) is for the proof of Proposition \(
  \ref{Y:quiv:prp:YBM}
\).

\begin{prp}
  \label{Y:quiv:prp:YBM_com}
  For an object $A$ with morphisms $\sigma,m,\eta$ and $S$, the following holds:
  \begin{itemize}
    \item $(m\otimes1_A,1_A\otimes m)$ is monic;
    \item $(A,m,\eta)$ is a monoid;
    \item \(
      (\ref{Y:suff:prp:basic:eq1:m1S_1m}),
      (\ref{Y:suff:prp:basic:eq3:1mS_m1}),
      (\ref{Y:suff:thm:YBM:eq1:(D1)S_1D}),
    \) and \(
      (\ref{Y:suff:thm:YBM:eq2:(1D)S_D1})
    \) hold.
  \end{itemize}
\end{prp}

\begin{proof}
  Let $\lambda,\mu,\nu,\xi\in\Lambda$.
  We will show that $(m\otimes1_A,1_A\otimes m)$ is monic.
  For morphisms $\phi,\psi\colon A^{\otimes3}\to A^{\otimes3}$, we assume that $(m\otimes1_A)\phi=(m\otimes1_A)\psi$ and $(1_A\otimes m)\phi=(1_A\otimes m)\psi$:
  \begin{align*}
    &
    (m\otimes1_A)\phi(\lambda\to\mu\to\nu\to\xi)
    =
    \lambda\to \nu_\phi\to\xi;\\
    &
    (m\otimes1_A)\psi(\lambda\to\mu\to\nu\to\xi)
    =
    \lambda\to \nu_\psi\to\xi;\\
    &
    (1_A\otimes m)\phi(\lambda\to\mu\to\nu\to\xi)
    =
    \lambda\to \mu_\phi\to\xi;\\
    &
    (1_A\otimes m)\psi(\lambda\to\mu\to\nu\to\xi)
    =
    \lambda\to \mu_\psi\to\xi.
  \end{align*}
  Here, we define $\mu_\phi,\nu_\phi,\mu_\psi,\nu_\psi\in\Lambda$ by \(
    \phi(\lambda\to\mu\to\nu\to\xi)=\lambda\to \mu_\phi\to \nu_\phi\to\xi
  \) and \(
    \psi(\lambda\to\mu\to\nu\to\xi)=\lambda\to \mu_\psi\to \nu_\psi\to\xi
  \).
  Therefore, we get $\mu_\phi=\mu_\psi$ and $\nu_\phi=\nu_\psi$.
  Since $\phi=\psi$, $(m\otimes1_A,1_A\otimes m)$ is monic.

  We can easily show that $(A,m,\eta)$ is a monoid:
  \begin{align*}
    &
    m(m\otimes1_A)(\lambda\to\mu\to\nu\to\xi)
    =
    \lambda\to\xi
    =
    m(1_A\otimes m)(\lambda\to\mu\to\nu\to\xi);\\
    &
    m(\eta\otimes1_A)(\lambda\to\lambda\to\mu)
    =
    \lambda\to\mu
    =
    l_A(\lambda\to\lambda\to\mu);\\
    &
    m(1_A\otimes \eta)(\lambda\to\mu\to\mu)
    =
    \lambda\to\mu
    =
    r_A(\lambda\to\mu\to\mu).
  \end{align*}

  Lastly, we get \(
    (\ref{Y:suff:prp:basic:eq1:m1S_1m})
  \) and \(
    (\ref{Y:suff:thm:YBM:eq1:(D1)S_1D})
  \) as follows:
  \begin{align*}
    &
    (m\otimes1_A)S(\lambda\to\mu\to\nu\to\xi)
    =
    \lambda\to\mu\to\xi;\\
    &
    (1_A\otimes m)(\lambda\to\mu\to\nu\to\xi)
    =
    \lambda\to\mu\to\xi,\\
    &
    (\Delta^r\otimes1_A)S(\lambda\to\mu\to\nu\to\xi)
    =
    \lambda\to\mu\to\nu\to\mu\to\xi;\\
    &
    (1_A\otimes\Delta^l)(\lambda\to\mu\to\nu\to\xi)
    =
    \lambda\to\mu\to\nu\to\mu\to\xi.
  \end{align*}
  Similarly, we can show \(
    (\ref{Y:suff:prp:basic:eq3:1mS_m1})
  \) and \(
    (\ref{Y:suff:thm:YBM:eq2:(1D)S_D1})
  \).
\end{proof}

\begin{lem}
  \label{Y:quiv:lem2:YBM_Y}
  For morphisms $S,\Delta^l,\Delta^r,M^l,$ and $M^r$, the following hold:
  \begin{align*}
    (\ref{Y:quiv:lem2:YBM_Y:eq1:M(MS1)_MS(1M)})
    \Leftrightarrow
    (\ref{Y:suff:thm:YBM:eq5:M(MS1)_MS(1M)});
    \quad
    (\ref{Y:quiv:lem2:YBM_Y:eq2:MS(M1)_M(1MS)})
    \Leftrightarrow
    (\ref{Y:suff:thm:YBM:eq6:MS(M1)_M(1MS)});
    \quad
    (\ref{Y:quiv:lem2:YBM_Y:eq3:MD_1})
    \Leftrightarrow
    (\ref{Y:suff:thm:YBM:eq3:MDl_1});
    \quad
    (\ref{Y:quiv:lem2:YBM_Y:eq3:MD_1})
    \Leftrightarrow
    (\ref{Y:suff:thm:YBM:eq4:MDr_1}).
  \end{align*}
  Here, for $\lambda,\mu,\nu,\xi,o\in\Lambda$, \(
    (\ref{Y:quiv:lem2:YBM_Y:eq1:M(MS1)_MS(1M)}),
    (\ref{Y:quiv:lem2:YBM_Y:eq2:MS(M1)_M(1MS)}),
  \) and \(
    (\ref{Y:quiv:lem2:YBM_Y:eq3:MD_1})
  \) are given by
  \begin{align}
    & \label{Y:quiv:lem2:YBM_Y:eq1:M(MS1)_MS(1M)}
    \langle\langle\lambda,\nu,\mu\rangle,\xi,o\rangle
    =
    \langle\lambda,\langle\nu,\xi,o\rangle,\mu\rangle,\\
    & \label{Y:quiv:lem2:YBM_Y:eq2:MS(M1)_M(1MS)}
    \langle\xi,\langle\lambda,\mu,\nu\rangle,o\rangle
    =
    \langle\lambda,\mu,\langle\xi,\nu,o\rangle\rangle,\\
    & \label{Y:quiv:lem2:YBM_Y:eq3:MD_1}
    \langle\lambda,\mu,\lambda\rangle
    =
    \mu.
  \end{align}
\end{lem}

\begin{proof}
  For $\lambda\to\mu\to\nu\to\xi\to o\in A^{\otimes4}$ and $\lambda\to\mu\to\nu\in A^{\otimes2}$,
  \begin{align*}
    &
    M^r(M^lS\otimes1_A)(\lambda\to\mu\to\nu\to\xi\to o)
    =
    \lambda\to\langle\langle\lambda,\nu,\mu\rangle,\xi,o\rangle\to o;\\
    &
    M^lS(1_A\otimes M^r)(\lambda\to\mu\to\nu\to\xi\to o)
    =
    \lambda\to\langle\lambda,\langle\nu,\xi,o\rangle,\mu\rangle\to o;\\
    &
    M^l\Delta^l(\lambda\to\mu\to\nu)
    =
    \lambda\to\langle\lambda,\mu,\lambda\rangle\to\nu.
  \end{align*}
  Therefore, \(
    (\ref{Y:quiv:lem2:YBM_Y:eq1:M(MS1)_MS(1M)})
    \Leftrightarrow
    (\ref{Y:suff:thm:YBM:eq5:M(MS1)_MS(1M)})
  \) and \(
    (\ref{Y:quiv:lem2:YBM_Y:eq3:MD_1})
    \Leftrightarrow
    (\ref{Y:suff:thm:YBM:eq3:MDl_1})
  \).
  Similarly, we can show \(
    (\ref{Y:quiv:lem2:YBM_Y:eq2:MS(M1)_M(1MS)})
    \Leftrightarrow
    (\ref{Y:suff:thm:YBM:eq6:MS(M1)_M(1MS)})
  \) and \(
    (\ref{Y:quiv:lem2:YBM_Y:eq3:MD_1})
    \Leftrightarrow
    (\ref{Y:suff:thm:YBM:eq4:MDr_1})
  \).
\end{proof}

\begin{proof}[Proof of Proposition $\ref{Y:quiv:prp:YBM}$]
  From Proposition \(
    \ref{Y:quiv:prp:YBM_com}
  \), we get $(m\otimes1_A,1_A\otimes m)$ being monic, $(A,m,\eta)$ a monoid, and morphisms $m,\eta,\sigma,$ and $S$ satisfy \(
    (\ref{Y:suff:prp:basic:eq1:m1S_1m}),
    (\ref{Y:suff:prp:basic:eq3:1mS_m1}),
    (\ref{Y:suff:thm:YBM:eq1:(D1)S_1D}),
  \) and \(
    (\ref{Y:suff:thm:YBM:eq2:(1D)S_D1})
  \).
  In addition, we can easily show that $\sigma$ satisfies \(
    (\ref{Y:suff:prp:ass:eq3:ms_m})
  \) in Case \(
    \ref{Y:quiv:prp:YBM:eq1},
    \ref{Y:quiv:prp:YBM:eq2},
    \ref{Y:quiv:prp:YBM:eq3},
    \ref{Y:quiv:prp:YBM:eq4},
    \ref{Y:quiv:prp:YBM:eq5},
  \) and \(
    \ref{Y:quiv:prp:YBM:eq6}
  \).
  
  Firstly, we will show that $(A,m,\sigma)$ is left weak braided in Case \(
    \ref{Y:quiv:prp:YBM:eq1},
    \ref{Y:quiv:prp:YBM:eq2},
    \ref{Y:quiv:prp:YBM:eq4},
  \) and \(
    \ref{Y:quiv:prp:YBM:eq6}
  \).
  For a morphism $\phi\colon A^{\otimes3}\to A^{\otimes3}$, we define $\mu_\phi,\nu_\phi\in\Lambda$ by $\phi(\lambda\to\mu\to\nu\to\xi)=\lambda\to\mu_\phi\to\nu_\phi\to\xi$.
  We assume that $\phi$ satisfies $(m\otimes1_A)\phi=m\otimes1_A$:
  \begin{align*}
    & (m\otimes1_A)\phi(\lambda\to\mu\to\nu\to\xi)
    = \lambda\to\nu_\phi\to\xi,\\
    & (m\otimes1_A)(\lambda\to\mu\to\nu\to\xi)
    = \lambda\to\nu\to\xi.
  \end{align*}
  Therefore, $\nu_\phi=\nu$.
  In Case \(
    \ref{Y:quiv:prp:YBM:eq1},
    \ref{Y:quiv:prp:YBM:eq2},
    \ref{Y:quiv:prp:YBM:eq4},
  \) and \(
    \ref{Y:quiv:prp:YBM:eq6}
  \),
  \begin{align*}
    \langle\lambda,\mu_\phi,\langle\mu_\phi,\nu_\phi,\xi\rangle\rangle
    =
    \langle\lambda,\mu,\langle\mu,\nu,\xi\rangle\rangle.
  \end{align*}
  For example, in Case \(
    \ref{Y:quiv:prp:YBM:eq1}
  \), both sides of the above equation are equal to $f(\lambda)(gfg)(\nu)\inv g^2(\xi)$.
  Therefore, $(A,m,\sigma)$ is left weak braided in Case \(
    \ref{Y:quiv:prp:YBM:eq1},
    \ref{Y:quiv:prp:YBM:eq2},
    \ref{Y:quiv:prp:YBM:eq4},
  \) and \(
    \ref{Y:quiv:prp:YBM:eq6}
  \).
  Similarly, $(A,m,\sigma)$ is right weak braided in Case \(
    \ref{Y:quiv:prp:YBM:eq1},
    \ref{Y:quiv:prp:YBM:eq3},
    \ref{Y:quiv:prp:YBM:eq5},
  \) and \(
    \ref{Y:quiv:prp:YBM:eq6}
  \).

  Secondly, we get \(
    (\ref{Y:quiv:lem2:YBM_Y:eq3:MD_1})
  \) in Case \(
    \ref{Y:quiv:prp:YBM:eq2},
    \ref{Y:quiv:prp:YBM:eq3},
    \ref{Y:quiv:prp:YBM:eq4},
  \) and \(
    \ref{Y:quiv:prp:YBM:eq5}
  \).
  For example, in Case \(
    \ref{Y:quiv:prp:YBM:eq2}
  \), \(
    \langle\lambda,\mu,\lambda\rangle
    =
    \lambda\lambda\inv\mu
    =
    \mu
  \).
  By Lemma \(
    \ref{Y:quiv:lem2:YBM_Y}
  \), we get \(
    (\ref{Y:suff:thm:YBM:eq3:MDl_1})
  \) and \(
    (\ref{Y:suff:thm:YBM:eq4:MDr_1})
  \).

  Finally, we can show \(
    (\ref{Y:quiv:lem2:YBM_Y:eq1:M(MS1)_MS(1M)})
  \) in Case \(
    \ref{Y:quiv:prp:YBM:eq4}
  \) and \(
    \ref{Y:quiv:prp:YBM:eq2}
  \):
  For example in Case \(
    \ref{Y:quiv:prp:YBM:eq4}
  \), both hand sides of \(
    (\ref{Y:quiv:lem2:YBM_Y:eq1:M(MS1)_MS(1M)})
  \) is equal to \(
    \xi o\inv \nu\mu\inv \lambda
  \).
  By Lemma \(
    \ref{Y:quiv:lem2:YBM_Y}
  \), we get \(
    (\ref{Y:suff:thm:YBM:eq5:M(MS1)_MS(1M)})
  \).
  Similarly, we can show \(
    (\ref{Y:suff:thm:YBM:eq6:MS(M1)_M(1MS)})
  \) in Case \(
    \ref{Y:quiv:prp:YBM:eq3}
  \) and \(
    \ref{Y:quiv:prp:YBM:eq5}
  \).

  In conclusion, we can show that $\sigma$ is a Yang-Baxter morphism in Case \(
    \ref{Y:quiv:prp:YBM:eq1},
    \ref{Y:quiv:prp:YBM:eq2},
    \ref{Y:quiv:prp:YBM:eq3},
    \ref{Y:quiv:prp:YBM:eq4},
    \ref{Y:quiv:prp:YBM:eq5},
  \) and \(
    \ref{Y:quiv:prp:YBM:eq6}
  \):
  \begin{itemize}
    \item $\sigma$ in Case \(
      \ref{Y:quiv:prp:YBM:eq1}
    \) and \(
      \ref{Y:quiv:prp:YBM:eq6}
    \) are Yang-Baxter morphisms by Case \(
      \ref{Y:suff:thm:YBM:case1:C}
    \) of Theorem \(
      \ref{Y:suff:thm:YBM}
    \).

    \item $\sigma$ in Case \(
      \ref{Y:quiv:prp:YBM:eq2}
    \) and \(
      \ref{Y:quiv:prp:YBM:eq4}
    \) are Yang-Baxter morphisms by Case \(
      \ref{Y:suff:thm:YBM:case2:L}
    \) of Theorem \(
      \ref{Y:suff:thm:YBM}
    \).
    
    \item $\sigma$ in Case \(
      \ref{Y:quiv:prp:YBM:eq3}
    \) and \(
      \ref{Y:quiv:prp:YBM:eq5}
    \) are Yang-Baxter morphisms by Case \(
      \ref{Y:suff:thm:YBM:case3:R}
    \) of Theorem \(
      \ref{Y:suff:thm:YBM}
    \).
  \end{itemize}
\end{proof}

We introduce examples following Case \(
  \ref{Y:quiv:prp:YBM:eq1}
\) and \(
  \ref{Y:quiv:prp:YBM:eq6}
\) of Proposition \(
  \ref{Y:quiv:prp:YBM}
\) by giving endomorphisms $f$ and $g$.

\begin{ex}
  Let $\Lambda=\mathfrak{S}_4$.
  We define endomorphisms $f,g\colon \Lambda\to\Lambda$ by
  \begin{align*}
    f(\lambda)=(1,2)\lambda(1,2),\quad
    g(\lambda)=(3,4)\lambda(3,4)\quad
    (\lambda,(1,2),(3,4)\in\Lambda).
  \end{align*}
  By Case \(
    \ref{Y:quiv:prp:YBM:eq1}
  \) and \(
    \ref{Y:quiv:prp:YBM:eq6}
  \) of Proposition \(
    \ref{Y:quiv:prp:YBM}
  \), we get Yang-Baxter morphisms $\sigma\colon A\otimes A\to A\otimes A$ as follows:
  \begin{align*}
    &
    \sigma(\lambda\to\mu\to\nu)
    =
    \lambda\to
    (1,2)\lambda(3,4)\mu\inv(1,2)\nu(3,4)
    \to\nu,\\
    &
    \sigma(\lambda\to\mu\to\nu)
    =
    \lambda\to
    (3,4)\nu(1,2)\mu\inv(3,4)\lambda(1,2)
    \to\nu.
  \end{align*}
\end{ex}

From Proposition \(
  \ref{Y:quiv:prp:YBM}
\), we get Proposition \(
  \ref{Y:quiv:prp:YBMbrackets}
\) about the ternary operation $\langle\cdot,\cdot,\cdot\rangle$~\cite[Theorem 3.2]{Shibukawa2007}.
Proposition \(
  \ref{Y:quiv:prp:YBMbrackets}
\) will be used in Section \(
  \ref{R}
\).

\begin{prp}
  \label{Y:quiv:prp:YBMbrackets}
  We assume that a pair $(f,g)$ is commuting.
  If the ternary operation $\langle\cdot,\cdot,\cdot\rangle$ is one of the cases in Proposition \(
    \ref{Y:quiv:prp:YBM}
  \), then
  \begin{align*}
    & \langle\lambda,\langle\lambda,\mu,\nu\rangle,\langle\langle\lambda,\mu,\nu\rangle,\nu,\xi\rangle\rangle
    = \langle\lambda,\mu,\langle\mu,\nu,\xi\rangle\rangle;\\
    & \langle\langle\lambda,\mu,\nu\rangle,\nu,\xi\rangle
    = \langle\langle\lambda,\mu,\langle\mu,\nu,\xi\rangle\rangle,\langle\mu,\nu,\xi\rangle,\xi\rangle.
  \end{align*}
\end{prp}

\begin{proof}
  Since $\sigma$ in Proposition \(
    \ref{Y:quiv:prp:YBM}
  \) is a Yang-Baxter morphism, for $\lambda\to\mu\to\nu\to\xi\in A^{\otimes3}$,
  \begin{align*}
    & 
    (\sigma\otimes1_A)(1_A\otimes\sigma)(\sigma\otimes1_A)(\lambda\to\mu\to\nu\to\xi)\\
    =
    & 
    (1_A\otimes\sigma)(\sigma\otimes1_A)(1_A\otimes\sigma)(\lambda\to\mu\to\nu\to\xi).
  \end{align*}
  We calculate both sides of the above equation:
  \begin{align*}
    &
    \text{LHS}
    =
    \lambda
    \to
    \langle\lambda,\langle\lambda,\mu,\nu\rangle,\langle\langle\lambda,\mu,\nu\rangle,\nu,\xi\rangle\rangle
    \to
    \langle\langle\lambda,\mu,\nu\rangle,\nu,\xi\rangle
    \to
    \xi;\\
    &
    \text{RHS}
    =
    \lambda
    \to
    \langle\lambda,\mu,\langle\mu,\nu,\xi\rangle\rangle
    \to
    \langle\langle\lambda,\mu,\langle\mu,\nu,\xi\rangle\rangle,\langle\mu,\nu,\xi\rangle,\xi\rangle
    \to
    \xi.
  \end{align*}
  Therefore, we get the claim.
\end{proof}

We can get another Yang-Baxter morphisms by Proposition \(
  \ref{Y:quiv:prp:YBM_in_Q(A')}
\). 

\begin{prp}
  \label{Y:quiv:prp:YBM_in_Q(A')}
  Let $A'\in\Set$ and $A\coloneq Q(A')$.
  For a morphism in $\Set$ $\sigma'\colon A'\times A'\to A'\times A'$ and a ternary operation $\langle\cdot,\cdot,\cdot\rangle\colon\Lambda^3\to\Lambda$, we define a morphism in $\Ql$ $\sigma\colon A\otimes A\to A\otimes A$ by
  $(a,b\in A',\lambda,\mu,\nu\in\Lambda)$
  \begin{align*}
    \sigma(\lambda\xrightarrow{a}\mu\xrightarrow{b}\nu)
    =
    \lambda
    \xrightarrow{\sigma'_L(a,b)}
    \langle\lambda,\mu,\nu\rangle
    \xrightarrow{\sigma'_R(a,b)}
    \nu.
  \end{align*}
  Here $\sigma'_L,\sigma'_R\colon A'\times A'\to A'$ is given by $\sigma'(a,b)=(\sigma'_L(a,b),\sigma'_R(a,b))$.

  If a morphism in $\Set$ $\sigma'$ is given by one $\sigma$ of the cases in Proposition \(
    \ref{Y:set:prp:YBM}
  \) and a ternary operation $\langle\cdot,\cdot,\cdot\rangle$ by one of the cases in Proposition \(
    \ref{Y:quiv:prp:YBM}
  \), then $\sigma$ is a Yang-Baxter morphism on $A\otimes A$ in $\Ql$.
\end{prp}

Proposition \(
  \ref{Y:quiv:prp:YBM_in_Q(A')}
\) can be proven by Proposition \(
  \ref{Y:quiv:prp:YBMbrackets}
\) and Lemma \(
  \ref{Y:quiv:lem:chi_psi_omega}
\).
Lemma \(
  \ref{Y:quiv:lem:chi_psi_omega}
\) will be also used in the proof of Proposition \(
  \ref{R:quiv:prp:taurho}
\).

\begin{lem}
  \label{Y:quiv:lem:chi_psi_omega}
  For a nonempty set $A'\in\Set$, let $A\coloneq Q(A')$.
  For maps $\chi',\psi',\omega'\colon {A'}^2\to {A'}^2$ and ternary operations \(
    \langle\cdot,\cdot,\cdot\rangle_\chi,
    \langle\cdot,\cdot,\cdot\rangle_\psi,
    \langle\cdot,\cdot,\cdot\rangle_\omega
    \colon \Lambda^3\to\Lambda
  \), we define morphisms $\chi,\psi,\omega\colon A\otimes A\to A\otimes A$ by
  \begin{align*}
    &
    \chi(\lambda\xrightarrow{a}\mu\xrightarrow{b}\nu)
    =
    \lambda
    \xrightarrow{\chi'_L(a,b)}
    \langle\lambda,\mu,\nu\rangle_\chi
    \xrightarrow{\chi'_R(a,b)}
    \nu
    \quad
    (\chi'(a,b)=(\chi'_L(a,b),\chi'_R(a,b))),\\
    &
    \psi(\lambda\xrightarrow{a}\mu\xrightarrow{b}\nu)
    =
    \lambda
    \xrightarrow{\psi'_L(a,b)}
    \langle\lambda,\mu,\nu\rangle_\psi
    \xrightarrow{\psi'_R(a,b)}
    \nu
    \quad
    (\psi'(a,b)=(\psi'_L(a,b),\psi'_R(a,b))),\\
    &
    \omega(\lambda\xrightarrow{a}\mu\xrightarrow{b}\nu)
    =
    \lambda
    \xrightarrow{\omega'_L(a,b)}
    \langle\lambda,\mu,\nu\rangle_\omega
    \xrightarrow{\omega'_R(a,b)}
    \nu
    \quad
    (\omega'(a,b)=(\omega'_L(a,b),\omega'_R(a,b))).
  \end{align*}
  Then, the following two conditions are equivalent:
  \begin{itemize}
    \item The morphisms $\chi,\psi,$ and $\omega$ satisfy
    \begin{align*}
      (\chi\otimes1_A)(1_A\otimes\psi)(\omega\otimes1_A)
      =
      (1_A\otimes\omega)(\psi\otimes1_A)(1_A\otimes\chi),
    \end{align*}
    \item The maps $\chi',\psi',\omega'$ and the ternary operations \(
      \langle\cdot,\cdot,\cdot\rangle_\chi,
      \langle\cdot,\cdot,\cdot\rangle_\psi,
      \langle\cdot,\cdot,\cdot\rangle_\omega
    \) satisfy $(\lambda,\mu,\nu,\xi\in\Lambda)$
    \begin{align*}
      & (\chi'\times1_{A'})(1_{A'}\times\psi')(\omega'\times1_{A'})
      = (1_{A'}\times\omega')(\psi'\times1_{A'})(1_{A'}\times\chi');\\
      & \langle\lambda,\langle\lambda,\mu,\nu\rangle_\omega,\langle\langle\lambda,\mu,\nu\rangle_\omega,\nu,\xi\rangle_\psi\rangle_\chi
      = \langle\lambda,\mu,\langle\mu,\nu,\xi\rangle_\chi\rangle_\psi;\\
      & \langle\langle\lambda,\mu,\nu\rangle_\omega,\nu,\xi\rangle_\psi
      = \langle\langle\lambda,\mu,\langle\mu,\nu,\xi\rangle_\chi\rangle_\psi,\langle\mu,\nu,\xi\rangle_\chi,\xi\rangle_\omega.
    \end{align*}
  \end{itemize}
\end{lem}

\begin{proof}
  For $\lambda\xrightarrow{a}\mu\xrightarrow{b}\nu\xrightarrow{c}\xi\in A^{\otimes 3}$,
  \begin{align*}
    &
    (\chi\otimes1_A)(1_A\otimes\psi)(\omega\otimes1_A)(
      \lambda
      \xrightarrow{a}
      \mu
      \xrightarrow{b}
      \nu
      \xrightarrow{c}
      \xi
    )\\
    =&
    (\chi\otimes1_A)(1_A\otimes\psi)(
      \lambda
      \xrightarrow{\omega'_L(a,b)}
      \langle\lambda,\mu,\nu\rangle_\omega
      \xrightarrow{\omega'_R(a,b)}
      \nu
      \xrightarrow{c}
      \xi
    )\\
    =&
    (\chi\otimes1_A)(
      \lambda
      \xrightarrow{\omega'_L(a,b)}
      \langle\lambda,\mu,\nu\rangle_\omega
      \xrightarrow{\psi'_L(\omega'_R\times1_{A'})(a,b,c)}
      \langle\langle\lambda,\mu,\nu\rangle_\omega,\nu,\xi\rangle_\psi
      \xrightarrow{\psi'_R(\omega'_R\times1_{A'})(a,b,c)}
      \xi
    )\\
    =&
    \lambda
    \xrightarrow{\chi'_L(1_{A'}\times\psi'_L)(\omega'_L\times\omega'_R\times1_{A'})(a,b,a,b,c)}
    \langle\lambda,\langle\lambda,\mu,\nu\rangle_\omega,\langle\langle\lambda,\mu,\nu\rangle_\omega,\nu,\xi\rangle_\psi\rangle_\chi\\
    &
    \xrightarrow{\chi'_R(1_{A'}\times\psi'_L)(\omega'_L\times\omega'_R\times1_{A'})(a,b,a,b,c)}
    \langle\langle\lambda,\mu,\nu\rangle_\omega,\nu,\xi\rangle_\psi
    \xrightarrow{\psi'_R(\omega'_R\times1_{A'})(a,b,c)}
    \xi;\\
    &
    (1_A\otimes\omega)(\psi\otimes1_A)(1_A\otimes\chi)(
      \lambda
      \xrightarrow{a}
      \mu
      \xrightarrow{b}
      \nu
      \xrightarrow{c}
      \xi
    )\\
    =&
    (1_A\otimes\omega)(\psi\otimes1_A)(
      \lambda
      \xrightarrow{a}
      \mu
      \xrightarrow{\chi'_L(b,c)}
      \langle\mu,\nu,\xi\rangle_\chi
      \xrightarrow{\chi'_R(b,c)}
      \xi
    )\\
    =&
    (1_A\otimes\omega)(
      \lambda
      \xrightarrow{\psi'_L(1_{A'}\times\chi'_L)(a,b,c)}
      \langle\lambda,\mu,\langle\mu,\nu,\xi\rangle_\chi\rangle_\psi
      \xrightarrow{\psi'_R(1_{A'}\times\chi'_L)(a,b,c)}
      \langle\mu,\nu,\xi\rangle_\chi
      \xrightarrow{\chi'_R(b,c)}
      \xi
    )\\
    =&
    \lambda
    \xrightarrow{\psi'_L(1_{A'}\times\chi'_L)(a,b,c)}
    \langle\lambda,\mu,\langle\mu,\nu,\xi\rangle_\chi\rangle_\psi
    \xrightarrow{\omega'_L(\psi'_R\times1_{A'})(1_{A'}\times\chi'_L\times\chi'_R)(a,b,c,b,c)}\\
    &
    \langle\langle\lambda,\mu,\langle\mu,\nu,\xi\rangle_\chi\rangle_\psi,\langle\mu,\nu,\xi\rangle_\chi,\xi\rangle_\omega
    \xrightarrow{\omega'_R(\psi'_R\times1_{A'})(1_{A'}\times\chi'_L\times\chi'_R)(a,b,c,b,c)}
    \xi.
  \end{align*}
  From Proposition \(
    \ref{Y:set:prp:LR}
  \), the claim holds.
\end{proof}

\section{The reflection equation}
\label{R}
In this section, we will construct reflection morphisms by means of two theorems:
(i) Theorem $\ref{R:const:thm:taurho}$ claims a way to construct reflection morphisms on $A\otimes A$ by morphisms $\tau$ and $\rho$ associated with the Yang-Baxter morphism $\sigma$;
(ii) Theorem $\ref{R:const:thm:others}$ claims a way to construct reflection morphisms on $A\otimes X$ from a reflection morphism $\kappa$ on $A\otimes A$ and morphisms $m,\eta,m_X,$ and $\iota$.
We also show Corollary $\ref{R:const:cor:all}$ from the above theorems.
This construction is one of the main results of this paper.
Moreover, we first show some propositions and examples in $\Set$.
Using these propositions and examples in $\Set$, we introduce some examples of reflection morphisms in $\Ql$.

In this section, let $\C=(\C,\otimes,I,\alpha,l,r)$ be a tensor category and $A,X\in\C$.
Similarly to Section $\ref{Y}$, for simplicity, we consider the associator $\alpha$ as a identity natural transformation.

We take morphisms $\sigma,m,\eta,\tau,\rho,\kappa,m_X,$ and $\iota$ as
\begin{itemize}
  \item $\sigma\colon A\otimes A\to A\otimes A$,
  \item $m     \colon A\otimes A\to A$,
  \item $\eta  \colon I\to A$,
  \item $\tau,\rho,\kappa\colon A\otimes A\to A\otimes A$,
  \item $m_X   \colon A\otimes X\to X         $,
  \item $\iota \colon A\otimes X\to A\otimes X$
\end{itemize}
and define morphisms $\delta^l$ and $\delta^r$ by Section \(
  \ref{cat}
\).

\subsection{Construction}
\label{R:const}
Throughout this subsection, let $\sigma$ be a Yang-Baxter morphism.

\begin{thm}
  \label{R:const:thm:taurho}
  If morphisms $\sigma,\tau,$ and $\rho$ satisfy
  \begin{align}
    &
    \label{R:const:thm:taurho:eq1:all}
    (\tau\otimes1_A   )(1_A \otimes\sigma)(\rho\otimes1_A   )
    =
    (1_A   \otimes\rho)(\sigma\otimes1_A )(1_A   \otimes\tau);\\
    &
    \label{R:const:thm:taurho:eq2:tau}
    (\sigma\otimes1_A )(1_A   \otimes\tau)(\tau  \otimes1_A )
    =
    (1_A \otimes\tau  )(\tau\otimes1_A   )(1_A \otimes\sigma);\\
    &
    \label{R:const:thm:taurho:eq3:rho}
    (\rho  \otimes1_A )(1_A   \otimes\rho)(\sigma\otimes1_A )
    =
    (1_A \otimes\sigma)(\rho\otimes1_A   )(1_A \otimes\rho  ),
  \end{align}
  then $\tau\rho$ is a reflection morphism on $A\otimes A$ for $\sigma$.
\end{thm}

\begin{proof}
  We will show that the morphism $\tau\rho$ satisfies the reflection equation:
  \begin{align*}
    (\sigma\otimes1_A)(1_A\otimes\tau\rho)(\sigma\otimes1_A)(1_A\otimes\tau\rho)
    =
    (1_A\otimes\tau\rho)(\sigma\otimes1_A)(1_A\otimes\tau\rho)(\sigma\otimes1_A).
  \end{align*}
  By \(
    (\ref{R:const:thm:taurho:eq1:all})
  \) and \(
    (\ref{R:const:thm:taurho:eq2:tau})
  \), the LHS of the above equation is equal to
  \begin{align*}
    (1_A\otimes\tau  )(\tau  \otimes1_A)(1_A\otimes\sigma)
    (1_A\otimes\sigma)(\rho  \otimes1_A)(1_A\otimes\rho  ).
  \end{align*}
  Similarly, the RHS is equal to the same formula by \(
    (\ref{R:const:thm:taurho:eq1:all})
  \) and \(
    (\ref{R:const:thm:taurho:eq3:rho})
  \).
  Therefore, the claim holds.
\end{proof}

Proposition \(
  \ref{cat:prp:sigma^2}
\) can also be easily shown from Theorem \(
  \ref{R:const:thm:taurho}
\) by $\sigma=\tau=\rho$.

\begin{thm}
  \label{R:const:thm:others}
  Let $(A,m,\eta)$ be left-unital and $\kappa$ a reflection morphism on $A\otimes A$.
  If morphisms $m,\eta,\kappa,m_X,$ and $\iota$ satisfy
  \begin{align}
    &\label{R:const:thm:others:eq1}
    \iota(1_A\otimes m_X)
    =
    (m\otimes1_X)(1_A\otimes\iota)
    ;\\
    &\label{R:const:thm:others:eq2}
    (\kappa\otimes1_X)(1_A\otimes\iota)
    =
    (1_A\otimes\iota)(\kappa\otimes1_X)(1_A\otimes\iota)
    ,
  \end{align}
  then
  \begin{align*}
    k\coloneq (1_A\otimes m_X)(\kappa\otimes1_X)\big(1_A\otimes\iota\delta^l_X\big)
  \end{align*}
  is a reflection morphism on $A\otimes X$ for $\sigma$.
\end{thm}

\begin{proof}
  Firstly, we will show
  \begin{align}
    \label{R:const:thm:others:pf:eq1}
    (1_{A\otimes A}\otimes \iota\delta^l_X)(\sigma\otimes1_X)(1_{A\otimes A}\otimes m_X)
    =
    \sigma\otimes\iota.
  \end{align}
  By the naturality of $\delta^l$ and $(\ref{R:const:thm:others:eq1})$, the LHS of $(\ref{R:const:thm:others:pf:eq1})$ equals to
  \begin{align*}
    \sigma\otimes(m\otimes1_X)(1_A\otimes\iota)\delta^l_{A\otimes X}.
  \end{align*}
  Applying naturality of $\delta^l$ again, the above formula equals to
  \begin{align*}
    \sigma\otimes(m\otimes1_X)\delta^l_{A\otimes X}\iota.
  \end{align*}
  By Proposition $\ref{cat:prp:dlr}$ and the left-unitality of $(A,m,\eta)$, the above formula coincides with the RHS of $(\ref{R:const:thm:others:pf:eq1})$.
  Therefore, $(\ref{R:const:thm:others:pf:eq1})$ holds.

  Next, we will show the following equation to prove the claim:
  \begin{align}
    \label{R:const:thm:others:pf:eq2}
    \begin{split}
      &
      \Big\{
        (\sigma\otimes1_X)\big(
          1_A\otimes
          (1_A\otimes m_X)(\kappa\otimes1_X)(1_A\otimes\iota\delta^l_X)
        \big)
      \Big\}^2\\
      =&
      \Big\{
        \big(
          1_A\otimes
          (1_A\otimes m_X)(\kappa\otimes1_X)(1_A\otimes\iota\delta^l_X)
        \big)(\sigma\otimes1_X)
      \Big\}^2.
    \end{split}
  \end{align}
  By $(\ref{R:const:thm:others:pf:eq1})$, the LHS of $(\ref{R:const:thm:others:pf:eq2})$ is equal to
  \begin{align*}
    (\sigma\otimes1_X)
    (1_{A\otimes A}\otimes m_X)
    (1_A\otimes\kappa\otimes1_X)
    (\sigma\otimes\iota)
    (1_A\otimes\kappa\otimes1_X)
    (1_{A\otimes A}\otimes\iota\delta^l_X).
  \end{align*}
  By $(\ref{R:const:thm:others:eq2})$, the above formula is equal to
  \begin{align*}
    (1_{A\otimes A}\otimes m_X)\big(
      (\sigma\otimes1_A)(1_A\otimes\kappa)
      (\sigma\otimes1_A)(1_A\otimes\kappa)
    \otimes1_X\big)
    (1_{A\otimes A}\otimes\iota\delta^l_X).
  \end{align*}

  By $(\ref{R:const:thm:others:pf:eq1})$, the RHS of $(\ref{R:const:thm:others:pf:eq2})$ is equal to
  \begin{align*}
    (1_{A\otimes A}\otimes m_X)
    (1_A\otimes\kappa\otimes1_X)
    (\sigma\otimes\iota)
    (1_A\otimes\kappa\otimes1_X)
    (1_{A\otimes A}\otimes\iota\delta^l_X)
    (\sigma\otimes1_X).
  \end{align*}
  By $(\ref{R:const:thm:others:eq2})$, the above formula is equal to
  \begin{align*}
    (1_{A\otimes A}\otimes m_X)\big(
      (1_A\otimes\kappa)(\sigma\otimes1_A)
      (1_A\otimes\kappa)(\sigma\otimes1_A)
    \otimes1_X\big)
    (1_{A\otimes A}\otimes\iota\delta^l_X).
  \end{align*}
  Therefore, $(\ref{R:const:thm:others:pf:eq2})$ holds since $\kappa$ is a reflection morphism on $A\otimes A$ for $\sigma$.
\end{proof}

From Theorem \(
  \ref{R:const:thm:taurho},
\) and \(
  \ref{R:const:thm:others}
\), we get Corollary \(
  \ref{R:const:cor:all}
\).

\begin{cor}
  \label{R:const:cor:all}
  Let $(A,m,\eta)$ be left-unital, and $\kappa\coloneq\tau\rho$.
  If morphisms $\sigma,m,\tau,\rho,\kappa,m_X,$ and $\iota$ satisfy \(
    (\ref{R:const:thm:taurho:eq1:all}),
    (\ref{R:const:thm:taurho:eq2:tau}),
    (\ref{R:const:thm:taurho:eq3:rho}),
    (\ref{R:const:thm:others:eq1})
  \) and \(
    (\ref{R:const:thm:others:eq2}),
  \)
  then
  \begin{align}
    \label{R:const:cor:all:eq}
    k
    \coloneq
    (1_A\otimes m_X)
    (\tau\rho\otimes1_X)
    (1_A\otimes\iota\delta^l_X)
  \end{align}
  is a reflection morphism on $A\otimes X$ for $\sigma$.
\end{cor}

\subsection{Propositions in $\Set$}
\label{R:set}
We will show propositions of this subsection for the next subsection.

In this subsection, let a tensor category $\C$ be $\Set\coloneq(\Set,\times,I_{\Set}\coloneq\{\bullet\},\alpha,l,r)$, $A$ and $X$ objects of $\Set$, and $(A,\cdot,e_A)$ a group.
We take morphisms $\sigma,m,\eta,\tau,\rho,\kappa,m_X,$ and $\iota$ as
\begin{itemize}
  \item $\sigma \colon A\times A\to A\times A$,
  \item $m      \colon A\times A\to A$,
  \item $\eta   \colon I        \to A$,
  \item $\tau,\rho,\kappa \colon A\times A\to A\times A$,
  \item $m_X    \colon A\times X\to X$,
  \item $\iota  \colon A\times X\to A\times X$,
\end{itemize}

In this subsection, let $f,g\colon A\to A$ be group endomorphisms of $(A,\cdot,e_A)$ and $h_\tau,h_\rho\colon A\to A$ maps.
We also call a pair of maps $(h_\tau,h_\rho)$ a commuting iff $h_\tau\circ h_\rho=h_\rho\circ h_\tau$.

\begin{prp}
  \label{R:set:prp:taurho}
  Let $(h_\tau,h_\rho)$ be a commuting pair, and endomorphisms $f,g$ satisfy $f\circ g=g\circ f=1_A$.
  If morphisms $\sigma,\tau,$ and $\rho$ are given by one of the cases in Proposition \(
    \ref{Y:set:prp:YBM}
  \) and
  \begin{align*}
    \tau(a,b)=(g(b),h_\tau(a)),\quad
    \rho(a,b)=(h_\rho(b),f(a))\quad
    (a,b\in A),
  \end{align*}
  then $\sigma,\tau,$ and $\rho$ satisfy \(
    (\ref{R:const:thm:taurho:eq1:all}),
    (\ref{R:const:thm:taurho:eq2:tau}),
  \) and \(
    (\ref{R:const:thm:taurho:eq3:rho})
  \).
\end{prp}

\begin{proof}
  By $f$ and $g$ being endomorphisms of $(A,\cdot,e_A)$, we get
  \begin{align*}
    f\sigma_L=\sigma_L(f\times f);\quad
    f\sigma_R=\sigma_R(f\times f);\quad
    g\sigma_L=\sigma_L(g\times g);\quad
    g\sigma_R=\sigma_R(g\times g).
  \end{align*}
  Since these equations and $f\circ g=g\circ f=1_A$, we get \(
    (\ref{R:const:thm:taurho:eq1:all}),
    (\ref{R:const:thm:taurho:eq2:tau}),
  \) and \(
    (\ref{R:const:thm:taurho:eq3:rho})
  \)$(a,b,c\in A)$:
  \begin{align*}
    &
    (\tau\times1_A)(1_A\times\sigma)(\rho\times1_A)(a,b,c)
    =
    (g\sigma_L(f\times1_A)(a,c),(h_\tau h_\rho)(b),\sigma_R(f\times1_A)(a,c));\\
    &
    (1_A\times\rho)(\sigma\times1_A)(1_A\times\tau)(a,b,c)
    =
    (\sigma_L(1_A\times g)(a,c),(h_\rho h_\tau)(b),f\sigma_R(1_A\times g)(a,c)),\\
    &
    (\sigma\times1_A)(1_A\times\tau)(\tau\times1_A)(a,b,c)
    =
    (\sigma_L(g\times g)(b,c),\sigma_R(g\times g)(b,c),h_\tau^2(a));\\
    &
    (1_A\times\tau)(\tau\times1_A)(1_A\times\sigma)(a,b,c)
    =
    (g\sigma_L(b,c),g\sigma_R(b,c),h_\tau^2(a)),\\
    &
    (\rho\times1_A)(1_A\times\rho)(\sigma\times1_A)(a,b,c)
    =
    (h_\rho^2(c),f\sigma_L(a,b),f\sigma_R(a,b));\\
    &
    (1_A\times\sigma)(\rho\times1_A)(1_A\times\rho)(a,b,c)
    =
    (h_\rho^2(c),\sigma_L(f\times f)(a,b),\sigma_R(f\times f)(a,b)).
  \end{align*}
  Here, maps $\sigma_L,\sigma_R\colon A\times A\to A$ are given by $\sigma(a,b)=(\sigma_L(a,b),\sigma_R(a,b))$.
\end{proof}

The following definitions are for Proposition \(
  \ref{R:set:prp:others}
\).

\begin{dfn}[Left $A$-set]
  For a group $(A,\cdot,e_A)$, we call $(X,\cdot_X)$ a left $A$-set iff a set $X$ and a map $\cdot_X\colon A\times X\to X$ satisfy
  \begin{align*}
    a\cdot_X(b\cdot_X x)=(a\cdot b)\cdot_Xx;\quad
    e_A\cdot_Xx=x\quad
    (a,b\in A,x\in X).
  \end{align*}
\end{dfn}

\begin{dfn}[Left $A$-map]
  For a group $(A,\cdot,e_A)$, let $(X,\cdot_X)$ and $(Y,\cdot_Y)$ be left $A$-sets.
  We call $\theta\colon(X,\cdot_X)\to(Y,\cdot_Y)$ a left $A$-map iff a map $\theta\colon X\to Y$ satisfies
  \begin{align*}
    \theta(a\cdot_X x)=a\cdot_Y\theta(x)\quad
    (a\in A,x\in X).
  \end{align*}
\end{dfn}

Since $(A,\cdot,e_A)$ is a group, $(A,\cdot)$ is a left $A$-set.
In this subsection, let $(X,\cdot_X)$ be a left $A$-set, $\theta\colon X\to A$ a left $A$-map, and fix an element $e_X\in X$ such that $\theta(e_X)=e_A$.
For simplicity, we omit the product symbol $\cdot$ and the action symbol $\cdot_X$.

We can show the following propositions by simple calculations.

\begin{prp}
  \label{R:set:prp:others}
  We define morphisms $m,\eta,m_X,$ and $\iota$ by $(a,b\in A,x\in X)$
  \begin{align*}
    m(a,b)=ab,\quad
    \eta(\bullet)=e_A,\quad
    m_X(a,x)=ax,\quad
    \iota(a,x)=(a\theta(x),e_X).
  \end{align*}
  Then, $(A,m,\eta)$ is a left-unital, and morphisms $\kappa,m_X,$ and $\iota$ satisfy \(
    (\ref{R:const:thm:others:eq1})
  \) and \(
    (\ref{R:const:thm:others:eq2})
  \).
\end{prp}

Proposition \(
  \ref{R:set:prp:othersLR}
\) is for proofs in the next subsection.

\begin{prp}
  \label{R:set:prp:othersLR}
  For morphisms $\kappa$ and $\iota$, we define maps $\kappa_L,\kappa_R\colon A\times A\to A$, $\iota_L\colon A\times X\to A$, and $\iota_R\colon A\times X\to X$ by $(a,b\in A,x\in X)$
  \begin{align*}
    \kappa(a,b) = (\kappa_L(a,b),\kappa_R(a,b)),\quad
    \iota(a,x) = (\iota_L(a,x),\iota_R(a,x)).
  \end{align*}
  Then, the following two conditions are equivalent:
  \begin{itemize}
    \item The morphisms $\kappa,\iota,m_X$ and $m$ satisfy \(
      (\ref{R:const:thm:others:eq1})
    \) and \(
      (\ref{R:const:thm:others:eq2})
    \);
    \item For $a,b\in A,x\in X$,
    \begin{align*}
      & \iota_L(1_A\times m_X)(a,b,x)
      = m(1_A\times\iota_L)(a,b,x);\\
      & \iota_R(1_A\times m_X)(a,b,x)
      = \iota_R(b,x);\\
      & \kappa_R(1_A\times\iota_L)(a,b,x)
      = \iota_L(\kappa_R\times1_X)(1_A\times\iota_L\times\iota_R)(a,b,x,b,x);\\
      & \iota_R(b,x)
      = \iota_R(\kappa_R\times1_X)(1_A\times\iota_L\times\iota_R)(a,b,x,b,x).
    \end{align*}
  \end{itemize}
\end{prp}

\subsection{Examples in $\Ql$}
\label{R:quiv}
In this subsection, let $A'$ and $X'$ be objects of $\Set$, $(A',\cdot,e_{A'})$ a group, $(X',\cdot_{X'})$ a left $A'$-set, $\theta\colon (X',\cdot_{X'})\to(A',\cdot_{A'})$ a left $A'$-map satisfying $\exists e_{X'}\in X',\theta(e_{X'})=e_{A'}$.

We take morphisms in $\Set$ $\sigma',m',\eta',\tau',\rho',\kappa',m'_{X'},$ and $\iota'$ as
\begin{itemize}
  \item $\sigma' \colon A'\times A'\to A'\times A'$,
  \item $m'      \colon A'\times A'\to A'$,
  \item $\eta'   \colon I_{\Set}   \to A'$,
  \item $\tau',\rho',\kappa'\colon A'\times A'\to A'\times A'$,
  \item $m'_{X'} \colon A'\times X'\to X'$,
  \item $\iota'  \colon A'\times X'\to A'\times X'$,
\end{itemize}
and define morphisms $m',\eta',m_{X'}',$ and $\iota'$ by $(a,b\in A', x\in X')$
\begin{align*}
  m'(a,b)=ab,\quad
  \eta'(\bullet)=e_{A'},\quad
  m'_{X'}(a,x)=ax,\quad
  \iota'(a,x)=(\iota'_L(a,x),\iota'_R(a,x))=(a\theta(x),e_{X'}).
\end{align*}
Moreover, we define maps $\sigma'_L,\sigma'_R,\tau'_L,\tau'_R,\rho'_L,\rho'_R,\kappa'_L,\kappa'_R\colon A'\times A'\to A'$, $\iota'_L\colon A'\times X'\to A'$, and $\iota'_R\colon A'\times X'\to X'$ by
\begin{align*}
  \phi'(a,b)=(\phi'_L(a,b),\phi'_R(a,b)),\quad
  \iota'(a,x)=(\iota'_L(a,x),\iota'_R(a,x))\quad
  (a,b\in A',x\in X').
\end{align*}
Here, $\phi'\in\{\sigma',\tau',\rho',\kappa'\}$.

In this subsection, let a tensor category $\C$ be $\Ql\coloneq(\Ql,\otimes,I,\alpha,l,r)$.
Also, for objects $A',X'\in\Set$ and a functor $Q\colon\Set\to\Ql$ given by Section \(
  \ref{Y}
\), we define objects $A,X\in\Ql$ by $A\coloneq Q(A')$ and $X\coloneq Q(X')$.
For morphisms of $\Set$ $m',\eta',m_{X'}',\iota',\sigma',\tau',\rho',\kappa'$ and ternary operations \(
  \langle\cdot,\cdot,\cdot\rangle,
  \langle\cdot,\cdot,\cdot\rangle_\tau,
  \langle\cdot,\cdot,\cdot\rangle_\rho,
  \langle\cdot,\cdot,\cdot\rangle_\kappa,
  \langle\cdot,\cdot,\cdot\rangle_\iota
  \colon \Lambda^3\to\Lambda
\), we define morphisms of $\Ql$ $\sigma,m,\eta,\tau,\rho,\kappa,m_X,$ and $\iota$ by
\begin{itemize}
  \item $\sigma\colon A\otimes A\to A\otimes A,\quad
    \sigma(\lambda\xrightarrow{a}\mu\xrightarrow{b}\nu)
    =
    \lambda
    \xrightarrow{\sigma_L'(a,b)}
    \langle\lambda,\mu,\nu\rangle
    \xrightarrow{\sigma_R'(a,b)}
    \nu
  $,
  \item $m\colon A\otimes A\to A,\quad
    m(\lambda\xrightarrow{a}\mu\xrightarrow{b}\nu)
    =
    \lambda
    \xrightarrow{m'(a,b)}
    \nu
  $,
  \item $\eta\colon I_{\Ql}\to A,\quad
    \eta(\lambda\to\lambda)
    =
    \lambda
    \xrightarrow{\eta'(\bullet)}
    \lambda
  $,
  \item $\tau\colon A\otimes A\to A\otimes A,\quad
    \tau(\lambda\xrightarrow{a}\mu\xrightarrow{b}\nu)
    =
    \lambda
    \xrightarrow{\tau_L'(a,b)}
    \langle\lambda,\mu,\nu\rangle_\tau
    \xrightarrow{\tau_R'(a,b)}
    \nu
  $,
  \item $\rho\colon A\otimes A\to A\otimes A,\quad
    \rho(\lambda\xrightarrow{a}\mu\xrightarrow{b}\nu)
    =
    \lambda
    \xrightarrow{\rho_L'(a,b)}
    \langle\lambda,\mu,\nu\rangle_\rho
    \xrightarrow{\rho_R'(a,b)}
    \nu
  $,
  \item $\kappa\colon A\otimes A\to A\otimes A,\quad
    \kappa(\lambda\xrightarrow{a}\mu\xrightarrow{b}\nu)
    =
    \lambda
    \xrightarrow{\kappa_L'(a,b)}
    \langle\lambda,\mu,\nu\rangle_\kappa
    \xrightarrow{\kappa_R'(a,b)}
    \nu
  $,
  \item $m_X\colon A\otimes X\to X,\quad
    m_X(\lambda\xrightarrow{a}\mu\xrightarrow{x}\nu)
    =
    \lambda
    \xrightarrow{m_X'(a,x)}
    \nu
  $,
  \item $\iota\colon A\otimes X\to A\otimes X,\quad
    \iota(\lambda\xrightarrow{a}\mu\xrightarrow{x}\nu)
    =
    \lambda
    \xrightarrow{\iota_L'(a,x)}
    \langle\lambda,\mu,\nu\rangle_\iota
    \xrightarrow{\iota_R'(a,x)}
    \nu
  $.
\end{itemize}
Here, we use the arrows representation given by Section \(
  \ref{Y}
\).

Let $\sigma'\colon A'\times A'\to A'\times A'$ be a Yang-Baxter morphism in $\Set$.

\begin{prp}\label{R:quiv:prp:taurho}
  For group endomorphisms $f,g,f_\rho ,g_\tau \colon\Lambda\to\Lambda$, let $(f,g),(f,f_\rho ),(f,g_\tau ),(g,f_\rho ),$ and $(g,g_\tau )$ be commuting pairs.
  We assume that $\sigma',\tau'$ and $\rho'$ satisfy
  \begin{align}
    & \label{R:quiv:prp:taurho:eq1}
    (\tau'\times1_{A'})(1_{A'}\times\sigma')(\rho'\times1_{A'})
    =
    (1_{A'}\times\rho')(\sigma'\times1_{A'})(1_{A'}\times\tau');\\
    & \label{R:quiv:prp:taurho:eq2}
    (\sigma'\times1_{A'})(1_{A'}\times\tau')(\tau'\times1_{A'})
    =
    (1_{A'}\times\tau')(\tau'\times1_{A'})(1_{A'}\times\sigma');\\
    & \label{R:quiv:prp:taurho:eq3}
    (\rho'\times1_{A'})(1_{A'}\times\rho')(\sigma'\times1_{A'})
    =
    (1_{A'}\times\sigma')(\rho'\times1_{A'})(1_{A'}\times\rho').
  \end{align}
  If the ternary operations \(
    \langle\cdot,\cdot,\cdot\rangle,
    \langle\cdot,\cdot,\cdot\rangle_\tau,
  \) and \(
    \langle\cdot,\cdot,\cdot\rangle_\rho
  \) are one of the following cases $(\lambda,\mu,\nu\in\Lambda)$:
  \begin{enumerate}
    \item \label{R:quiv:prp:taurho:case1}
    $\langle\lambda,\mu,\nu\rangle = f(\lambda)(fg)(\mu)^{-1}g(\nu)$;\\
    $\langle\lambda,\mu,\nu\rangle_\tau = f(\lambda)(fg_\tau )(\mu)^{-1}g_\tau (\nu)$;\\
    $\langle\lambda,\mu,\nu\rangle_\rho = f_\rho (\lambda)(f_\rho g)(\mu)^{-1}g(\nu)$,
    \item \label{R:quiv:prp:taurho:case2}
    $\langle\lambda,\mu,\nu\rangle=\langle\lambda,\mu,\nu\rangle_\tau=\langle\lambda,\mu,\nu\rangle_\rho=\lambda\nu\inv\mu$,
    \item \label{R:quiv:prp:taurho:case3}
    $\langle\lambda,\mu,\nu\rangle=\langle\lambda,\mu,\nu\rangle_\tau=\langle\lambda,\mu,\nu\rangle_\rho=\mu\lambda\inv\nu$,
    \item \label{R:quiv:prp:taurho:case4}
    $\langle\lambda,\mu,\nu\rangle=\langle\lambda,\mu,\nu\rangle_\tau=\langle\lambda,\mu,\nu\rangle_\rho=\mu\nu\inv\lambda$,
    \item \label{R:quiv:prp:taurho:case5}
    $\langle\lambda,\mu,\nu\rangle=\langle\lambda,\mu,\nu\rangle_\tau=\langle\lambda,\mu,\nu\rangle_\rho=\nu\lambda\inv\mu$,
    \item \label{R:quiv:prp:taurho:case6}
    $\langle\lambda,\mu,\nu\rangle = g(\nu)(fg)(\mu)^{-1}f(\lambda)$;\\
    $\langle\lambda,\mu,\nu\rangle_\tau = g_\tau (\nu)(fg_\tau )(\mu)^{-1}f(\lambda)$;\\
    $\langle\lambda,\mu,\nu\rangle_\rho = g(\nu)(f_\rho g)(\mu)^{-1}f_\rho (\lambda)$,
  \end{enumerate}
  then $\sigma,\tau$ and $\rho$ enjoy \(
    (\ref{R:const:thm:taurho:eq1:all}),
    (\ref{R:const:thm:taurho:eq2:tau}),
  \) and \(
    (\ref{R:const:thm:taurho:eq3:rho})
  \).
\end{prp}

Lemma \(
  \ref{R:quiv:lem:taurhobrackets}
\) is for the proof of Proposition \(
  \ref{R:quiv:prp:taurho}
\).

\begin{lem}
  \label{R:quiv:lem:taurhobrackets}
  Let $(f,g),(f,f_\rho ),(f,g_\tau ),(g,f_\rho ),$ and $(g,g_\tau )$ be commuting pairs.
  If ternary operations \(
    \langle\cdot,\cdot,\cdot\rangle,
    \langle\cdot,\cdot,\cdot\rangle_\tau,
  \) and \(
    \langle\cdot,\cdot,\cdot\rangle_\rho
  \) are one of the cases in Proposition $\ref{R:quiv:prp:taurho}$, then the following holds:
  \begin{align}
    & \label{R:quiv:lem:taurhobrackets:eq1}
    \langle\lambda,\mu,\langle\mu,\nu,\xi\rangle_\tau\rangle
    =
    \langle\lambda,\langle\lambda,\mu,\nu\rangle_\rho,\langle\langle\lambda,\mu,\nu\rangle_\rho,\nu,\xi\rangle\rangle_\tau,
    \\
    & \label{R:quiv:lem:taurhobrackets:eq2}
    \langle\langle\lambda,\mu,\langle\mu,\nu,\xi\rangle_\tau\rangle,\langle\mu,\nu,\xi\rangle_\tau,\xi\rangle_\rho
    =
    \langle\langle\lambda,\mu,\nu\rangle_\rho,\nu,\xi\rangle,
    \\
    & \label{R:quiv:lem:taurhobrackets:eq3}
    \langle\lambda,\mu,\langle\mu,\nu,\xi\rangle\rangle_\tau
    =
    \langle\lambda,\langle\lambda,\mu,\nu\rangle_\tau,\langle\langle\lambda,\mu,\nu\rangle_\tau,\nu,\xi\rangle_\tau\rangle,
    \\
    & \label{R:quiv:lem:taurhobrackets:eq4}
    \langle\langle\lambda,\mu,\langle\mu,\nu,\xi\rangle\rangle_\tau,\langle\mu,\nu,\xi\rangle,\xi\rangle_\tau
    =
    \langle\langle\lambda,\mu,\nu\rangle_\tau,\nu,\xi\rangle_\tau,
    \\
    & \label{R:quiv:lem:taurhobrackets:eq5}
    \langle\lambda,\mu,\langle\mu,\nu,\xi\rangle_\rho\rangle_\rho
    =
    \langle\lambda,\langle\lambda,\mu,\nu\rangle,\langle\langle\lambda,\mu,\nu\rangle,\nu,\xi\rangle_\rho\rangle_\rho,
    \\
    & \label{R:quiv:lem:taurhobrackets:eq6}
    \langle\langle\lambda,\mu,\langle\mu,\nu,\xi\rangle_\rho\rangle_\rho,\langle\mu,\nu,\xi\rangle_\rho,\xi\rangle
    =
    \langle\langle\lambda,\mu,\nu\rangle,\nu,\xi\rangle_\rho.
  \end{align}
\end{lem}

\begin{proof}
  We first consider Case \(
    \ref{R:quiv:prp:taurho:case1}
  \) in Proposition \(
    \ref{R:quiv:prp:taurho}
  \).
  For $\lambda,\mu,\nu,\xi\in\Lambda$,
  \begin{align*}
    & \langle\lambda,\mu,\langle\mu,\nu,\xi\rangle_\tau\rangle
    = f(\lambda)(gfg_\tau )(\nu)^{-1}(gg_\tau)(\xi);\\
    & \langle\lambda,\mu,\langle\mu,\nu,\xi\rangle\rangle_\tau
    = f(\lambda)(g_\tau fg)(\nu)\inv(g_\tau g)(\xi);\\
    & \langle\langle\lambda,\mu,\nu\rangle_\rho,\nu,\xi\rangle
    = (ff_\rho)(\lambda)(ff_\rho g)(\mu)^{-1}g(\xi);\\
    & \langle\langle\lambda,\mu,\nu\rangle,\nu,\xi\rangle_\rho
    = (f_\rho f)(\lambda)(f_\rho fg)(\mu)\inv g(\xi);\\
    & \langle\langle\lambda,\mu,\nu\rangle_\tau,\nu,\xi\rangle_\tau
    = (ff)(\lambda)(ffg_\tau)(\mu)^{-1}g_\tau(\xi);\\
    & \langle\lambda,\mu,\langle\mu,\nu,\xi\rangle_\rho\rangle_\rho
    = f_\rho(\lambda)(gf_\rho g)(\nu)^{-1}(gg)(\xi).
  \end{align*}
  These equations induce \(
    (\ref{R:quiv:lem:taurhobrackets:eq1}),
    (\ref{R:quiv:lem:taurhobrackets:eq2}),
    (\ref{R:quiv:lem:taurhobrackets:eq3}),
    (\ref{R:quiv:lem:taurhobrackets:eq4}),
    (\ref{R:quiv:lem:taurhobrackets:eq5}),
  \) and \(
    (\ref{R:quiv:lem:taurhobrackets:eq6})
  \).
  The proof is straightforward.
  Similarly, the claim holds in Case $\ref{R:quiv:prp:taurho:case6}$ of Proposition $\ref{R:quiv:prp:taurho}$.

  The proofs for Case \(
    \ref{R:quiv:prp:taurho:case2},
    \ref{R:quiv:prp:taurho:case3},
    \ref{R:quiv:prp:taurho:case4},
  \) and \(
    \ref{R:quiv:prp:taurho:case5}
  \) are straightforward by Proposition \(
    \ref{Y:quiv:prp:YBM}
  \) and \(
    \ref{Y:quiv:prp:YBMbrackets}
  \).
\end{proof}

We will show Proposition $\ref{R:quiv:prp:taurho}$.

\begin{proof}[Proof of Proposition $\ref{R:quiv:prp:taurho}$]
  From Lemma \(
    \ref{R:quiv:lem:taurhobrackets}
  \), we get \(
    (\ref{R:quiv:lem:taurhobrackets:eq1}),
    (\ref{R:quiv:lem:taurhobrackets:eq2}),
    (\ref{R:quiv:lem:taurhobrackets:eq3}),
    (\ref{R:quiv:lem:taurhobrackets:eq4}),
    (\ref{R:quiv:lem:taurhobrackets:eq5}),
  \) and \(
    (\ref{R:quiv:lem:taurhobrackets:eq6})
  \).
  By Lemma \(
    \ref{Y:quiv:lem:chi_psi_omega}
  \), we get \(
    (\ref{R:const:thm:taurho:eq1:all}),
    (\ref{R:const:thm:taurho:eq2:tau}),
  \) and \(
    (\ref{R:const:thm:taurho:eq3:rho})
  \):
  \begin{align*}
    (\ref{R:quiv:prp:taurho:eq1}),
    (\ref{R:quiv:lem:taurhobrackets:eq1}),
    (\ref{R:quiv:lem:taurhobrackets:eq2})
    \Rightarrow
    (\ref{R:const:thm:taurho:eq1:all});
    \quad
    (\ref{R:quiv:prp:taurho:eq2}),
    (\ref{R:quiv:lem:taurhobrackets:eq3}),
    (\ref{R:quiv:lem:taurhobrackets:eq4})
    \Rightarrow
    (\ref{R:const:thm:taurho:eq2:tau});
    \quad
    (\ref{R:quiv:prp:taurho:eq3}),
    (\ref{R:quiv:lem:taurhobrackets:eq5}),
    (\ref{R:quiv:lem:taurhobrackets:eq6})
    \Rightarrow
    (\ref{R:const:thm:taurho:eq3:rho}).
  \end{align*}
\end{proof}

We have constructed examples of $\sigma,\tau,$ and $\rho$ satisfying \(
  (\ref{R:const:thm:taurho:eq1:all}),
  (\ref{R:const:thm:taurho:eq2:tau}),
\) and \(
  (\ref{R:const:thm:taurho:eq3:rho})
\) by Proposition $\ref{R:quiv:prp:taurho}$.
From these examples, Proposition \(
  \ref{Y:quiv:prp:YBM}
\), and Theorem \(
  \ref{R:const:thm:taurho}
\), we get Corollary \(
  \ref{R:quiv:cor:taurho}
\).

\begin{cor}\label{R:quiv:cor:taurho}
  Let $(f,g),(f,f_\rho ),(f,g_\tau ),(g,f_\rho ),$ and $(g,g_\tau )$ be commuting pairs and $\sigma',\tau',$ and $\rho'$ satisfy \(
    (\ref{R:quiv:prp:taurho:eq1}),
    (\ref{R:quiv:prp:taurho:eq2}),
  \) and \(
    (\ref{R:quiv:prp:taurho:eq3})
  \).
  If ternary operations \(
    \langle\cdot,\cdot,\cdot\rangle,
    \langle\cdot,\cdot,\cdot\rangle_\tau,
  \) and \(
    \langle\cdot,\cdot,\cdot\rangle_\rho
  \) are one of the cases in Proposition $\ref{R:quiv:prp:taurho}$, then $\tau\rho$ is a reflection morphism on $A\otimes A$ for a Yang-Baxter morphism $\sigma$.
\end{cor}

\begin{prp}\label{R:quiv:prp:others}
  Let $(A',m',\eta')$ be left-unital in $\Set$ and morphisms in $\Set$ $m',\kappa',m_X',$ and $\iota'$ satisfy
  \begin{align}
    & \label{R:quiv:prp:others:eq1}
    \iota'(1_{A'}\times m'_{X'})
    =
    (m'\times1_{X'})(1_{A'}\times\iota');
    \\
    & \label{R:quiv:prp:others:eq2}
    (1_{A'}\times\iota')(\kappa'\times1_{X'})(1_{A'}\times\iota')
    =
    (\kappa'\times1_{X'})(1_{A'}\times\iota').
  \end{align}
  For a map $h\colon \Lambda\to\Lambda$, we define $\langle\cdot,\cdot,\cdot\rangle_\iota$ by $(\lambda,\mu,\nu\in\Lambda)$
  \begin{align*}
    \langle\lambda,\mu,\nu\rangle_\iota = h(\nu).
  \end{align*}
  Then, $(A,m,\eta)$ is left-unital, and morphisms $m,\kappa,\iota,$ and $m_X$ satisfy \(
    (\ref{R:const:thm:others:eq1})
  \) and \(
    (\ref{R:const:thm:others:eq2})
  \) in $\Ql$.
\end{prp}

\begin{proof}
  Firstly, by $(A',m',\eta')$ being left-unital, $(A,m,\eta)$ is left-unital $(\lambda\xrightarrow{\bullet}\lambda\xrightarrow{a}\mu\in I\otimes A)$:
  \begin{align*}
    &
    m(\eta\otimes1_A)(\lambda\xrightarrow{\bullet}\lambda\xrightarrow{a}\mu)
    =
    \lambda\xrightarrow{m'(\eta'\times1_A)(\bullet,a)}\mu;\\
    &
    l_A(\lambda\xrightarrow{\bullet}\lambda\xrightarrow{a}\mu)
    =
    \lambda\xrightarrow{l_{A'}(\bullet,a)}\mu.
  \end{align*}
  Next, for \(
    \lambda\xrightarrow{a}\mu\xrightarrow{b}\nu\xrightarrow{x}\xi\in A\otimes A\otimes X
  \),
  \begin{align*}
    &
    \iota(1_A\otimes m_X)(
      \lambda\xrightarrow{a}\mu\xrightarrow{b}\nu\xrightarrow{x}\xi
    )\\
    =&
    \lambda
    \xrightarrow{\iota'_L(1_{A'}\times m_X')(a,b,x)}
    h(\xi)
    \xrightarrow{\iota'_R(1_{A'}\times m_X')(a,b,x)}
    \xi;\\
    &
    (m\otimes1_X)(1_A\otimes \iota)(
      \lambda\xrightarrow{a}\mu\xrightarrow{b}\nu\xrightarrow{x}\xi
    )\\
    =&
    \lambda
    \xrightarrow{m'(1_{A'}\times\iota'_L)(a,b,x)}
    h(\xi)
    \xrightarrow{\iota'_R(b,x)}
    \xi,\\
    &
    (\kappa\otimes1_X)(1_A\otimes\iota)(
      \lambda\xrightarrow{a}\mu\xrightarrow{b}\nu\xrightarrow{x}\xi
    )\\
    =&
    \lambda
    \xrightarrow{\kappa'_L(1_{A'}\times\iota'_L)(a,b,x)}
    \langle\lambda,\mu,h(\xi)\rangle_\kappa
    \xrightarrow{\kappa'_R(1_{A'}\times\iota'_L)(a,b,x)}
    h(\xi)
    \xrightarrow{\iota'_R(b,x)}
    \xi;\\
    &
    (1_A\otimes\iota)(\kappa\otimes1_X)(1_A\otimes\iota)(
      \lambda\xrightarrow{a}\mu\xrightarrow{b}\nu\xrightarrow{x}\xi
    )\\
    =&
    \lambda
    \xrightarrow{
      \kappa'_L
      (1_{A'}\times\iota'_L)
      (a,b,x)
    }
    \langle\lambda,\mu,h(\xi)\rangle_\kappa
    \xrightarrow{
      \iota'_L
      (\kappa'_R\times1_{X'})
      (1_{A'}\times\iota'_L\times\iota'_R)
      (a,b,x,b,x)
    }
    h(\xi)\\
    &
    \xrightarrow{
      \iota'_R
      (\kappa'_R\times1_{X'})
      (1_{A'}\times\iota'_L\times\iota'_R)
      (a,b,x,b,x)
    }
    \xi.
  \end{align*}
  Since \(
    (\ref{R:quiv:prp:others:eq1})
  \) and \(
    (\ref{R:quiv:prp:others:eq2})
  \), we get \(
    (\ref{R:const:thm:others:eq1})
  \) and \(
    (\ref{R:const:thm:others:eq2})
  \) by Proposition \(
    \ref{R:set:prp:othersLR}
  \).
\end{proof}

We will construct reflection morphisms given by $(\ref{R:const:cor:all:eq})$ in $\Ql$ by means of Proposition \(
  \ref{Y:quiv:prp:YBM_in_Q(A')},
  \ref{R:set:prp:taurho},
  \ref{R:quiv:prp:taurho},
  \ref{R:set:prp:others},
  \ref{R:quiv:prp:others},
\) and Corollary \(
  \ref{R:const:cor:all}
\).

\begin{prp}
  \label{R:quiv:prp:all}
  We assume that
  \begin{itemize}
    \item $(A',\cdot,e_{A'})$ is a group;
    \item Let $\sigma'$ be one of the maps in Proposition \(
      \ref{Y:set:prp:YBM}
    \);
    \item for maps $h'_\tau,h'_\rho\colon A'\to A'$, $(h'_\tau,h'_\rho)$ is a commuting pair, and $h'\coloneq h_\tau'h_\rho'$;
    \item $(X',\cdot_{X'})$ is a left $A'$-set;
    \item $\theta\colon (X',\cdot_{X'})\to (A',\cdot)$ is a left $A'$-map. Fix an element $e_{X'}\in X'$ such that $\theta(e_{X'})=e_{A'}$;
    \item For group homomorphisms $f,g,f_\rho ,g_\tau \colon\Lambda\to\Lambda$ such that $(f,g),(f,f_\rho ),(f,g_\tau ),(g,f_\rho ),$ and $(g,g_\tau )$ are commuting pairs, \(
      \langle\cdot,\cdot,\cdot\rangle,
      \langle\cdot,\cdot,\cdot\rangle_\tau,
    \) and \(
      \langle\cdot,\cdot,\cdot\rangle_\rho
    \) are one of the cases in Proposition \(
      \ref{R:quiv:prp:taurho}
    \);
    \item $h\colon\Lambda\to\Lambda$ is a map.
  \end{itemize}
  Then, morphisms $(a,b\in A', x\in X', \lambda,\mu,\nu\in\Lambda)$
  \begin{align*}
    &
    \sigma(\lambda\xrightarrow{a}\mu\xrightarrow{b}\nu)
    =
    \lambda
    \xrightarrow{\sigma'_L(a,b)}
    \langle\lambda,\mu,\nu\rangle
    \xrightarrow{\sigma'_R(a,b)}
    \nu;\\
    &
    k(\lambda\xrightarrow{a}\mu\xrightarrow{x}\nu)
    =
    \lambda
    \xrightarrow{a}
    \langle\lambda,\langle\lambda,\mu,h(\nu)\rangle_\rho,h(\nu)\rangle_\tau
    \xrightarrow{h'(\theta(x))e_{X'}}
    \nu,
  \end{align*}
  are a Yang-Baxter morphism on $A\otimes A$ and a reflection morphism on $A\otimes X$ for $\sigma$.
\end{prp}

Following Proposition \(
  \ref{R:quiv:prp:all}
\), we will give ternary operations \(
  \langle\cdot,\cdot,\cdot\rangle,
  \langle\cdot,\cdot,\cdot\rangle_\tau,
\) and \(
  \langle\cdot,\cdot,\cdot\rangle_\rho
\) by the cases in Proposition \(
  \ref{R:quiv:prp:taurho}
\).

\begin{ex}
  \label{R:quiv:ex1}
  In Proposition \(
    \ref{R:quiv:prp:all}
  \), we assume that $(f,g),(f,f_\rho),(f,g_\tau),(g,f_\rho),(g,g_\tau)$ is commuting pairs.
  If morphisms 
  \begin{align*}
    &
    \sigma(\lambda\xrightarrow{a}\mu\xrightarrow{b}\nu)
    =
    \lambda
    \xrightarrow{\sigma'_L(a,b)}
    \langle\lambda,\mu,\nu\rangle
    \xrightarrow{\sigma'_R(a,b)}
    \nu;\\
    &
    k(\lambda\xrightarrow{a}\mu\xrightarrow{x}\nu)
    =
    \lambda
    \xrightarrow{a}
    \langle\lambda,\mu,\nu\rangle_k
    \xrightarrow{h'(\theta(x))e_{X'}}
    \nu
  \end{align*}
  are defined by one of the following cases $(a,b\in A', x\in X', \lambda,\mu,\nu\in\Lambda)$:
  \begin{enumerate}
    \item \label{R:quiv:ex1:case1} \(
      \langle\lambda,\mu,\nu\rangle  =f(\lambda)(f g)(\mu)^{-1}g(\nu);\\
      \langle\lambda,\mu,\nu\rangle_k=f(\lambda)(f g_\tau  g)(h(\nu))^{-1}(f g_\tau  f_\rho  g)(\mu)(f g_\tau  f_\rho )(\lambda)^{-1}g_\tau (h(\nu)),
    \)
    \item \label{R:quiv:ex1:case2} \(
      \langle\lambda,\mu,\nu\rangle  =\lambda\nu\inv\mu;\\
      \langle\lambda,\mu,\nu\rangle_k=\lambda h(\nu)\inv\lambda h(\nu)\inv\mu,
    \)
    \item \label{R:quiv:ex1:case3} \(
      \langle\lambda,\mu,\nu\rangle  =\mu\lambda\inv\nu;\\
      \langle\lambda,\mu,\nu\rangle_k=\mu\lambda\inv h(\nu)\lambda\inv h(\nu),
    \)
    \item \label{R:quiv:ex1:case4} \(
      \langle\lambda,\mu,\nu\rangle  =\mu\nu\inv\lambda;\\
      \langle\lambda,\mu,\nu\rangle_k=\mu h(\nu)\inv\lambda h(\nu)\inv\lambda,
    \)
    \item \label{R:quiv:ex1:case5} \(
      \langle\lambda,\mu,\nu\rangle  =\nu\lambda\inv\mu;\\
      \langle\lambda,\mu,\nu\rangle_k=h(\nu)\lambda\inv h(\nu)\lambda\inv\mu,
    \)
    \item \label{R:quiv:ex1:case6} \(
      \langle\lambda,\mu,\nu\rangle  =g(\nu)(fg)(\mu)\inv f(\lambda);\\
      \langle\lambda,\mu,\nu\rangle_k=g_\tau( h(\nu))(fg_\tau f_\rho)(\lambda)\inv (fg_\tau f_\rho g)(\mu) (fg_\tau g)( h(\nu))\inv f(\lambda),
    \)
  \end{enumerate}
  then $\sigma$ and $k$ are a Yang-Baxter morphism on $A\otimes A$ and a reflection morphism on $A\otimes X$ for $\sigma$.
\end{ex}

In Example \(
  \ref{R:quiv:ex2}
\), we give examples of Case \(
  \ref{R:quiv:ex1:case1}
\) and \(
  \ref{R:quiv:ex1:case6}
\) of Example \(
  \ref{R:quiv:ex1}
\).

\begin{ex}
  \label{R:quiv:ex2}
  Let $i,j\in\mathbb{N}$ and $i<j$.
  We take a group $(A',\cdot,e_{A'})$, a left $A'$-set $(X',\cdot_{X'})$, a left $A'$-map $\theta\colon (X',\cdot_{X'})\to(A',\cdot_{A'})$, a group $\Lambda$, and endomorphisms $f,g,f_\rho,g_\tau\colon \Lambda\to\Lambda$ as follows:
  \begin{itemize}
    \item $(A',\cdot,e_{A'})$ is a symmetric group $\mathfrak{S}_i$;
    \item Let $\sigma'$ is one of the maps in Proposition \(
      \ref{Y:set:prp:YBM}
    \);
    \item $h'\colon A'\to A'$ is a map;
    \item $(X',\cdot_{X'})$ is a symmetric group $\mathfrak{S}_j$ with an action $a\cdot_{X'}x\coloneq \pi(a)x$. Here $\pi\colon A'\to X'$ is the natural inclusion;
    \item Choose a set $T \subset \mathfrak{S}_j$ of representatives for the right cosets of $\pi(\mathfrak{S}_i)$ in $\mathfrak{S}_j$ with $e_{\mathfrak{S}_j} \in T$. Every $x \in \mathfrak{S}_j$ can be written uniquely as $x = \pi(a)t$, where $a \in \mathfrak{S}_i$ and $t \in T$. We define $\theta \colon X' \to A'$ by
    \[
        \theta(\pi(a)t) = a
        \qquad (a \in \mathfrak{S}_i,\ t \in T),
    \]
    and fix $e_{X'} := e_{\mathfrak{S}_j}$. Then, $\theta$ is a left $A'$-map and $\theta(e_{X'}) = e_{A'}$.
    \item $\Lambda$ is a symmetric group $\mathfrak{S}_7$;
    \item For $\lambda,(1,2),(3,4),(5,6),(6,7)\in\Lambda$, we define $f,g,f_\rho,$ and $g_\tau$ such that $(f,g),(f,f_\rho ),(f,g_\tau ),(g,f_\rho ),$ and $(g,g_\tau )$ are commuting pairs by
    \begin{align*}
      &
      f(\lambda)=(1,2)\lambda(1,2),\quad
      g(\lambda)=(3,4)\lambda(3,4),\\
      &
      f_\rho(\lambda)=(5,6)\lambda(5,6),\quad
      g_\tau(\lambda)=(6,7)\lambda(6,7);
    \end{align*}
    \item $h\colon\Lambda\to\Lambda$ is a map.
  \end{itemize}
  By Proposition $\ref{R:quiv:prp:all}$, if morphisms
  \begin{align*}
    & \sigma(\lambda\xrightarrow{a}\mu\xrightarrow{b}\nu)
    = \lambda\xrightarrow{\sigma'_L(a,b)}\langle\lambda,\mu,\nu\rangle\xrightarrow{\sigma'_R(a,b)}\nu;\\
    & k(\lambda\xrightarrow{a}\mu\xrightarrow{x}\nu)
    = \lambda\xrightarrow{a}\langle\lambda,\mu,\nu\rangle_k\xrightarrow{h'(\theta(x))e_{X'}}\nu
  \end{align*}
  are defined by one of the following cases $(\lambda,\mu,\nu\in\Lambda)$:
  \begin{itemize}
    \item \(
      \langle\lambda,\mu,\nu\rangle  =(1,2)\lambda(3,4)\mu\inv(1,2)\nu(3,4);\\
      \langle\lambda,\mu,\nu\rangle_k=(1,2)\lambda(3,4)(6,7)h(\nu)\inv(5,6)\mu(3,4)\lambda\inv(5,6)(1,2)h(\nu)(6,7),
    \)
    \item \(
      \langle\lambda,\mu,\nu\rangle  =(3,4)\nu(1,2)\mu\inv(3,4)\lambda(1,2);\\
      \langle\lambda,\mu,\nu\rangle_k=(6,7)h(\nu)(1,2)(5,6)\lambda\inv(3,4)\mu(5,6)h(\nu)\inv(3,4)(6,7)\lambda(1,2),
    \)
  \end{itemize}
  then $\sigma$ and $k$ are a Yang-Baxter morphism on $A\otimes A$ and a reflection morphism on $A\otimes X$ for $\sigma$.
\end{ex}

\section*{Acknowledgments}
I am grateful to my supervisor Youichi Shibukawa for invaluable guidance and discussion.

\bibliographystyle{amsplain}
\bibliography{references}

\end{document}